\documentclass{article}
\usepackage{graphicx} 
\usepackage{amsmath, amsfonts, amssymb, amsthm, mathtools, graphics, graphicx, url, hyperref, hypcap, a4wide, xargs}

\usepackage[top=2.5cm,
bottom=2.5cm,
left=2.5cm, 
right=2.5cm,
marginparwidth=1.75cm]{geometry}
\usepackage[explicit]{titlesec}
\usepackage{enumitem}
\usepackage[dvipsnames]{xcolor}
\usepackage{tikz,tikz-3dplot}
\usepackage[margin=0.6cm]{caption}
\hypersetup{
    colorlinks=true, 
    citecolor=MidnightBlue, 
    linkcolor=Periwinkle, 
    urlcolor=ForestGreen!50!black}
\usepackage{tikz}
\usetikzlibrary{patterns.meta}
\usepackage[noabbrev,capitalise,nameinlink]{cleveref}
\usepackage[backend=biber,bibencoding=utf8,style=alphabetic,maxnames=8,maxalphanames=8,useprefix=true]{biblatex}
\colorlet{geomInk}{SeaGreen!85} 
\colorlet{geomFill}{SeaGreen!25}
\colorlet{geomGreen}{ForestGreen!70!black}
\colorlet{geomOrange}{BurntOrange!85!black}
\colorlet{geomD}{Cerulean!70!MidnightBlue}
\colorlet{geomDFill}{SkyBlue!35}
\colorlet{geomCutterFill}{Apricot!40}
\colorlet{geomDA}{Plum}  
\colorlet{geomA}{MidnightBlue!80!black}

\tikzset{
    geometry/.style={
        x=1cm,
        y=1cm,
        line cap=round,
        line join=round,
        font=\small,
        every node/.append style={text=black}
    },
    hull/.style={
        fill=geomFill,
        draw=geomInk,
        line width=0.8pt
    },
    arrangement/.style={
        draw=black!35,
        line width=0.4pt,
        dash pattern=on 2pt off 2pt
    },
    segment/.style={
        draw=geomGreen,
        line width=1pt
    },
    cutter/.style={
        fill=geomCutterFill,
        draw=geomOrange,
        line width=0.8pt,
        dashed
    },
    point/.style={
        circle,
        fill=geomInk,
        draw=none,
        inner sep=0pt,
        outer sep=0pt,
        minimum size=4.6pt
    },
    A point/.style={
        point,
        fill=geomA
    },
    auxiliary point/.style={
        point,
        fill=white,
        draw=geomInk,
        line width=0.7pt
    },
    geom label/.style={
        inner sep=3pt
    },
    direction cone/.style={
        fill=geomDFill,
        draw=geomD,
        line width=0.7pt
    },
    adapted directions/.style={
        draw=geomDA,
        line width=0.7pt
    }
}

\theoremstyle{definition}
\newtheorem{theorem}{Theorem}[section]
\newtheorem{proposition}[theorem]{Proposition}
\newtheorem{lemma}[theorem]{Lemma}
\newtheorem{corollary}[theorem]{Corollary}

\crefname{conjecture}{Conjecture}{Conjectures}
\newtheorem{definition}[theorem]{Definition}
\newtheorem{examplex}[theorem]{Example}
\newenvironment{example}
{\pushQED{\qed}\examplex}
{\popQED\endexamplex}
\crefname{examplex}{Example}{Examples}
\newtheorem{remark}[theorem]{Remark}

\AtBeginEnvironment{lemma}{\crefalias{theorem}{lemma}}
\AtBeginEnvironment{proposition}{\crefalias{theorem}{proposition}}
\AtBeginEnvironment{remark}{\crefalias{theorem}{remark}}
\AtBeginEnvironment{corollary}{\crefalias{theorem}{corollary}}
\AtBeginEnvironment{example}{\crefalias{theorem}{examplex}}
\AtBeginEnvironment{definition}{\crefalias{theorem}{definition}}

\newcommand{\R}{\mathbb{R}} 
\renewcommand{\int}{{int}} 
\DeclareMathOperator{\conv}{conv} 
\DeclareMathOperator{\cone}{cone} 
\DeclareMathOperator{\cut}{cut} 
\DeclareMathOperator{\ess}{ess} 

\title{Planar directional hulls}
\author{Chiara Meroni, Leonid Monin, Ladina Moor}
\date{}

\begin{document}

\maketitle

\begin{abstract}
    We give a constructive description of the $D$-convex hull of a finite set in the plane, for any closed semialgebraic cone $D\subset\R^2$. We show that finitely many directions suffice to recover the hull. Alternatively, starting from the $\partial D$-convex hull, two steps of $D$-lamination are sufficient and in general necessary. Moreover, we determine the Carath\'eodory number of planar directional convexity. For any such cone spanning the plane, this number is three if $\R^2\setminus D$ has at most two connected components, and five otherwise. As a consequence, the $D$-convex hull of any planar compact semialgebraic set is semialgebraic.
\end{abstract}

\section{Introduction}
Directional convexity arises naturally in the vectorial calculus of variations. A classical example is rank-one convexity, a weakening of Morrey's notion of quasiconvexity~\cite{Morrey52:Quasiconvexity,Sverak92:RankOne}. Rank-one convex hulls also play a role in convex integration, where they are used to construct solutions of differential inclusions~\cite{MulSve99:ConvexIntegration}. The geometry of directional convex hulls is surprisingly subtle, already in the plane. This paper completes the planar classification of directional convex hulls for closed semialgebraic cones.

Let $D\subset\R^n$ be a cone. A function $f:\R^n\to\R$ is called $D$-convex if the restriction $t\longmapsto f(x+ty)$ is convex for every $x\in \R^n$ and every $y\in D$~\cite{Matousek01:DirectionalConvexity}. Since $y$ and $-y$ determine the same lines, we may assume that $D$ is origin-symmetric. Taking $D=\R^n$ gives ordinary convexity, while taking $D$ to be the union of the coordinate axes gives \emph{separate convexity}. The latter provides a direct link to rank-one convexity. On the plane of diagonal $2\times2$ matrices, the rank-one directions are precisely the two coordinate directions~\cite{Tartar93:SeparatelyConvex}. The \emph{$D$-convex hull} of a compact set $A$ is
\[
    \conv_D A=\left\{x\in\R^n \mid f(x)\leq \max_{y\in A}f(y)\text{ for every $D$-convex function }f\right\}.
\]
Matou\v{s}ek and Plech\'a\v{c} call this the \emph{functional} $D$-convex hull~\cite{MatPle98:SeparateCH}. A compact set $A$ is called \emph{$D$-convex} if $\conv_D A=A$. A second construction uses only segments in the prescribed directions. Let
\[
A^{(D,0)} = A, \qquad A^{(D, i+1)} = A^{(D, i)} \cup \left (\bigcup_{\substack{x,y \in A^{(D, i)} \\ y-x \in D}}[x,y] \right).
\]
The union $A^{(D,\infty)}=\bigcup_{j\geq0}A^{(D,j)}$ is the \emph{$D$-lamination hull} of $A$. Convexity along each segment gives $A^{(D,\infty)}\subset\conv_D A$. For $D=\R^n$ both constructions give the ordinary convex hull. In general, however, these sets may differ, see \cite[Example~1.4]{MatPle98:SeparateCH}.

Matou\v{s}ek and Plech\'a\v{c} gave an algorithm for computing the $D$-convex hull of a finite planar set in the case of separate convexity \cite{MatPle98:SeparateCH}. Fran\v{e}k and Matou\v{s}ek subsequently proved that, for any finite collection of planar directions, the hull of a finite point set is a finite union of polygons and can be computed in polynomial time \cite{FraMat09:DHullsPlane}.
We extend their results to closed semialgebraic cones $D$ in the plane, that can also contain whole two-dimensional sectors of directions. Our first theorem shows that, for each finite point set $A$, finitely many directions still suffice to recover its hull. It also gives a second construction linking it to the lamination hull: starting from the $\partial D$-convex hull for the boundary directions of $D$, two steps of $D$-lamination suffice.
\begin{theorem}\label{thm:main_adapted_cone_lamination}
    Let $A\subset \R^2$ be a finite set and let $D\subset \R^2$ be a closed origin-symmetric semialgebraic cone. Then, there exists a one-dimensional cone $D_A \subset \R^2$ such that 
    \[
    \conv_D A \overset{(i)}{=} \conv_{D_A} A \overset{(ii)}{=} (\conv_{\partial D} A)^{(D,2)}.
    \]
\end{theorem}

When $D$ contains sectors and is a proper subset of the plane, the adapted cone $D_A$ has a simple description. We start with the lines forming $\partial D$ and add the line spanned by $a-b$ for each pair of distinct points $a,b\in A$ with $a-b\in D$. Applying the finite-direction result of Fran\v{e}k and Matou\v{s}ek to this cone gives the following consequence.
\begin{corollary}
    Let $D\subset \R^2$ be a closed origin-symmetric semialgebraic cone. The $D$-convex hull of any finite set is a finite union of polygons whose edge directions belong to $D$.
\end{corollary}

Our second question is how many points are needed to witness membership in a directional convex hull. The \emph{Carath\'eodory number} $c(D)$ is the least integer $k$ such that, for every compact set $A$ and every $x\in\conv_D A$, there exists $B\subset A$ with $|B|\leq k$ and $x\in\conv_D B$. For ordinary convexity in the plane this number is three. For separate convexity, it is five in the plane~\cite[Proposition~5.3]{MatPle98:SeparateCH} and infinite in every dimension at least three~\cite[Proposition~2.2]{Matousek01:DirectionalConvexity}. There are no other known cases in the literature for which the Carath\'eodory number is finite (unless $D=\R^n$). Our second theorem shows that three and five exhaust the planar possibilities whenever the cone spans the plane, and determines which value occurs from the geometry of its complement.

\begin{theorem}\label{thm:main_caratheodory}
Let $D\subset\R^2$ be a closed origin-symmetric semialgebraic cone spanning $\R^2$. Then the Carath\'eodory number of $D$-convexity is
\[
c(D)=
\begin{cases}
3, & \text{if }\R^2\setminus D\text{ has at most two connected components},\\
5, & \text{if }\R^2\setminus D\text{ has at least four connected components}.
\end{cases}
\]
\end{theorem}
The semialgebraicity of the $D$-convex hulls of finite sets together with the finiteness of the Carath\'eodory number also give a semialgebraicity result.
\begin{corollary}\label{cor:main_semialg_hull_semialg}
    Let $D\subset \R^2$ be a closed semialgebraic cone. The $D$-convex hull of any compact semialgebraic set is semialgebraic.
\end{corollary}

The paper is organized as follows. In \cref{sec:preliminaries} we introduce the notation used throughout the paper and relate $T_3$ and $T_4$ configurations to the forbidden patterns characterizing separable sequences of permutations. In \cref{sec:filled_cone_to_boundary} we construct the $A$-adapted cone $D_A$ and prove the first equality in \cref{thm:main_adapted_cone_lamination}. The second equality is proved in \cref{sec:lamination}, where we also show that two lamination steps are necessary in general. Finally, in \cref{sec:Caratheodory} we give a combinatorial characterization of membership in the $D$-convex hull of a finite set, which we use to prove \cref{thm:main_caratheodory} and determine the Carath\'eodory number of planar directional convexity.

\paragraph{Acknowledgments.} 
The main part of the work was done while Monin and Moor were visitors at the ETH Institute for Theoretical Studies. They thank the ITS for its  hospitality and inspiring research environment. 

Meroni is supported by Dr. Max R\"ossler, the Walter Haefner Foundation, and the ETH Z\"urich Foundation.
Monin is partially supported by the SPP 2458 ``Combinatorial Synergies", funded by the Deutsche Forschungsgemeinschaft (DFG, German Research Foundation) -- project number 539974215, as well as Swiss National Science Foundation (SNSF) grant -- 224099. 

\paragraph{Declaration of AI use.}
The authors had established the finiteness of the Carath\'eodory number using the lamination techniques obtaining an upper bound of $8$ (see \cref{rmk:Caratheodory8}), while computational experiments suggested that the optimal bound was $5$. ChatGPT (GPT-6 Astra) suggested a proof strategy for obtaining this sharper bound, which the authors pursued in \cref{sec:Caratheodory} rather than an exhaustive analysis of the possible combinatorial configurations. ChatGPT was also used to improve the TikZ code for the figures. The authors developed, simplified, and reworked the arguments and wrote the final manuscript. They take full responsibility for its content.

\section{Preliminaries}\label{sec:preliminaries}

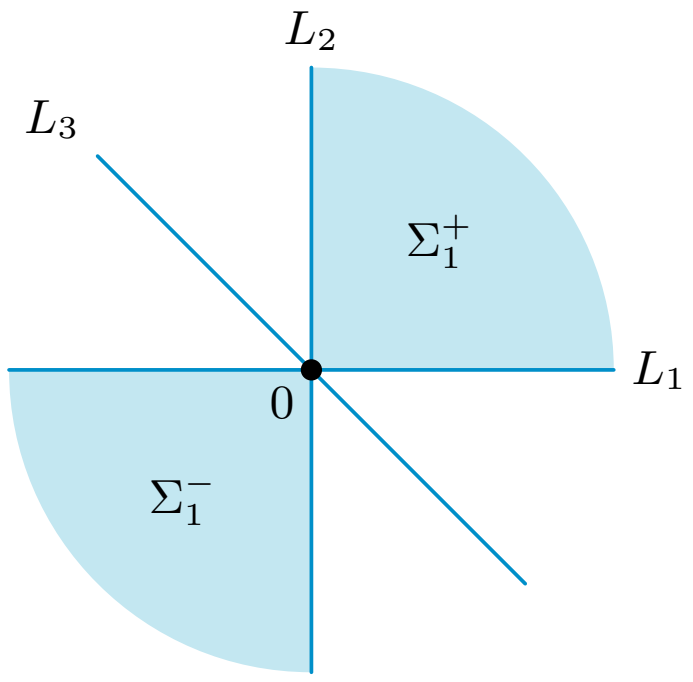
\begin{figure}[ht]
    \centering
    \begin{tikzpicture}[geometry]
    \path[fill=geomDFill] (0,0) -- (2,0)
        arc[start angle=0,end angle=90,radius=2] -- cycle;
    \path[fill=geomDFill] (0,0) -- (-2,0)
        arc[start angle=180,end angle=270,radius=2] -- cycle;

    \draw[geomD,line width=0.7pt] (180:2) -- (0:2)
        node[geom label,right] {$L_1$};
    \draw[geomD,line width=0.7pt] (270:2) -- (90:2)
        node[geom label,above] {$L_2$};
    \draw[geomD,line width=0.7pt] (315:2) -- (135:2)
        node[geom label,above left] {$L_3$};

    \node[geom label] at (45:1.2) {$\Sigma_1^+$};
    \node[geom label] at (225:1.2) {$\Sigma_1^-$};

    \fill[black] (0,0) circle (2pt);
    \node[geom label,below left,text=black] at (0,0) {$0$};
\end{tikzpicture}
    \caption{The blue cone $D$ and its boundary $\partial D = L_1 \cup L_2 \cup L_3$.}
    \label{fig:cone}
\end{figure}

Since the definitions of $D$-convex hull and $D$-lamination hull do not distinguish between $D$ and $D\cup(-D)$, we assume that $D$ is origin-symmetric. Let $L_1,\dots,L_m$ be the lines forming $\partial D$, as above. Write each line as the union of two opposite closed rays:
\[
L_i=L_i^+\cup L_i^-, \qquad L_i^+\cap L_i^-=\{0\}, \qquad L_i^-=-L_i^+.
\]
Choose their signs so that the rays occur counterclockwise in the order
\[
L_1^+,\dots,L_m^+,L_1^-,\dots,L_m^-.
\]
Let $\Sigma_i^+$ be the open sector between $L_i^+$ and $L_{i+1}^+$ in counterclockwise order, with the convention $L_{m+1}^+=L_1^-$, and set $\Sigma_i^-=-\Sigma_i^+$. These $2m$ sets are the connected components of $\R^2\setminus\bigcup_{i=1}^m L_i$ and are called \emph{elementary sectors}. In particular, $\Sigma_i^+\cap\Sigma_i^-=\emptyset$.
Their closures are denoted by $\overline{\Sigma_i^\pm}$. With this notation,
\[
D=\bigcup_{i=1}^m L_i\cup\bigcup_{j\in J}(\Sigma_j^+\cup\Sigma_j^-)
\]
for some $J\subset[m]$. See \cref{fig:cone} for an example. When convenient, we choose a \emph{generator} $v$ for a line $L$, namely a vector satisfying $L=\R v$.

Given two points $p,q \in \R^2$, we denote by $[p,q]$ the segment connecting them. We say that it is a \emph{$D$-segment} if $q-p \in D$. A finite set $A$ is said to be in \emph{general position with respect to $D$} if no two  points of $A$ are connected by a $D$-segment.

Recall the following localization result, which will allow us to work on $\conv_D A$ connected component by connected component.
\begin{lemma}[{\cite[Proposition 6.1]{Matousek01:DirectionalConvexity}}]\label{lemma:union_connected_comp}
    Let $C_1,\dots,C_k \subset \R^n$ be disjoint compact sets. If a compact set $A\subset\R^n$ satisfies $\conv_D A \subset \cup_{i=1}^k C_i$, then
    \[
    \conv_D A = \bigsqcup_{i=1}^k \conv_D(A \cap C_i).
    \]
\end{lemma}
This means that the points of $A$ that contribute to $(\conv_D A) \cap C_i$ are exclusively the points of $A$ that lie inside $C_i$. Therefore, up to substituting $A$ with $A\cap C_i$, we can assume that $\conv_D A$ is connected. In the case of a closed semialgebraic cone in $\R^2$, each pair $C_1, C_2$ of connected components of $\conv_D A$ satisfies the following: there exist $i\in[m]\setminus J$ and $p\in \R^2$ such that up to relabeling 
\[
    C_1\subset p+\Sigma_i^+,
    \qquad
    C_2\subset p+\Sigma_i^-.
\]
In \cref{sec:lamination,sec:Caratheodory} it will be convenient to introduce linear functions associated to any one-dimensional cone $D=\bigcup_{i=1}^m L_i$. For each $i\in[m]$, let $\ell_i$ be a linear function such that
\[
\ell_i^{-1}(0)=L_i.
\]
Let $A$ be a finite set of $N$ points in general position with respect to $D$. Each $\ell_i$ induces a strict ordering of $A$. Label the points as $A=\{a_1,\dots,a_N\}$, in increasing order of $\ell_1$, and define
\[
\pi_i(j)
=
1+\#\{a\in A:\ell_i(a)<\ell_i(a_j)\}.
\]
Thus $\pi_i(j)$ is the position of $a_j$ in the ordering induced by $\ell_i$. We collect these permutations in an $m\times N$ matrix $\Pi=(\pi_1,\dots,\pi_m)$, whose first row is $(1,\dots,N)$ and whose columns correspond to the points of $A$.

We say that $\Pi$ is \emph{separable} \cite[Definition 2.2]{AsiMan10:SeparablePermutations} if $N=1$, or if there is a partition $A=A_1\sqcup A_2$ into two nonempty sets such that, for every $i\in[m]$, either
\[
\max_{a\in A_1}\ell_i(a) < \min_{b\in A_2}\ell_i(b)
\qquad\text{or}\qquad
\max_{b\in A_2}\ell_i(b) < \min_{a\in A_1}\ell_i(a),
\]
and the orderings induced on $A_1$ and $A_2$ are themselves separable. In other words, we can repeatedly split the points into two groups, with one group entirely preceding the other in every ordering, until only singletons remain. The order of the two groups may depend on $i$. Geometrically, each split separates the two groups by a translate of each line $L_i$.

This property can be read from forbidden patterns. A \emph{pattern} is obtained by choosing some points and some of the linear functions, and recording the reciprocal positions of the chosen points under each chosen function. Two patterns are \emph{equivalent} if one can be obtained from the other by permuting rows, permuting columns simultaneously in all rows, and reversing individual orderings.
\begin{theorem}[{\cite[Theorem 2.6]{AsiMan10:SeparablePermutations}}]\label{thm:AM_separable_patterns}
    A sequence of $m$ permutations of $[N]$ is separable if and only if it does not contain a pattern equivalent to one of
    \[
    \sigma_4 =
    \begin{pmatrix}
        1 & 2 & 3 & 4 \\
        2 & 4 & 1 & 3
    \end{pmatrix},
    \qquad
    \sigma_3 =
    \begin{pmatrix}
        1 & 2 & 3 \\
        2 & 3 & 1 \\
        3 & 1 & 2
    \end{pmatrix}.
    \]
\end{theorem}
Separability allows us to split $A$ recursively into singletons without creating any additional points in its $D$-convex hull. Thus, if $A$ contains at least two points and $\conv_D A$ is connected, the associated sequence of permutations cannot be separable. The forbidden-pattern characterization therefore gives the following consequence.

\begin{corollary}\label{cor:forbidden_patterns}
Let $A\subset\R^2$ be a finite set in general position with respect to $D$, with $|A|\ge2$, and let $\Pi$ be the associated sequence of permutations. If $\conv_D A$ is connected, then $\Pi$ contains at least a pattern equivalent to $\sigma_3$ or $\sigma_4$.
\end{corollary}

To interpret the forbidden patterns geometrically, we introduce $T_k$ configurations with respect to $D$. This goes back to Tartar \cite{Ta79}.
\begin{definition}
We say that $k$ distinct points $a_1,\dots,a_k\in\R^2$ form a \emph{$T_k$ configuration (with respect to $D$)} if, after possibly relabeling them, there exist $p\in\R^2$, vectors $v_1,\dots,v_k\in D\setminus\{0\}$, and real numbers $\alpha_1,\dots,\alpha_k>1$ such that
\[
\sum_{i=1}^k v_i=0, \qquad
a_i=p+\sum_{j=1}^{i-1}v_j+\alpha_i v_i \quad\text{for every }i\in[k].
\]
\end{definition}

\begin{figure}[ht]
    \centering
    \begin{tikzpicture}[geometry]
    \begin{scope}[yshift=-0.5cm]
        \draw[geomD,line width=0.7pt] (180:1.25) -- (0:1.25)
            node[geomD,right] {$L_1$};
        \draw[geomD,line width=0.7pt] (270:1.25) -- (90:1.25)
            node[geomD,above] {$L_2$};
        \draw[geomD,line width=0.7pt] (315:1.25) -- (135:1.25)
            node[geomD,above left] {$L_3$};

        \fill[black] (0,0) circle (1.5pt);
        \node[geom label,below left] at (0,0) {$0$};
    \end{scope}

    \begin{scope}[xshift=4cm]
        \coordinate (a1) at (2,0);
        \coordinate (a2) at (1,-2);
        \coordinate (a3) at (-1,1);

        \path[fill=geomFill] (0,0) -- (1,0) -- (1,-1) -- cycle;

        \begin{scope}
            \clip (-1.4,-2.4) rectangle (2.4,1.4);

            \foreach \x in {-1,1,2}
                \draw[arrangement] (\x,-2.4) -- (\x,1.4);

            \foreach \y in {-2,0,1}
                \draw[arrangement] (-1.4,\y) -- (2.4,\y);

            \foreach \s in {-1,0,2}
                \draw[arrangement] (-4,{\s+4}) -- (4,{\s-4});
        \end{scope}

        \draw[geomInk,line width=0.8pt]
            (0,0) -- (1,0) -- (1,-1) -- cycle;
        \draw[geomInk,line width=0.8pt] (1,0) -- (a1);
        \draw[geomInk,line width=0.8pt] (1,-1) -- (a2);
        \draw[geomInk,line width=0.8pt] (0,0) -- (a3);

        \foreach \p in {(0,0),(1,0),(1,-1)}
            \node[auxiliary point] at \p {};

        \foreach \i in {1,2,3}
            \node[A point] at (a\i) {};

        \node[geomA,above right] at (a1) {$a_1$};
        \node[geomA,below right] at (a2) {$a_2$};
        \node[geomA,above left] at (a3) {$a_3$};

        \node[geom label,below left,text=black] at (0,0) {$p_1$};
        \node[geom label,above right,text=black] at (1,0) {$p_2$};
        \node[geom label,below left,text=black] at (1,-1) {$p_3$};
    \end{scope}
\end{tikzpicture}
    \caption{Left: the cone $D$. Right: $\conv_D A$ forming a $T_3$ configuration.}
    \label{fig:T3}
\end{figure}
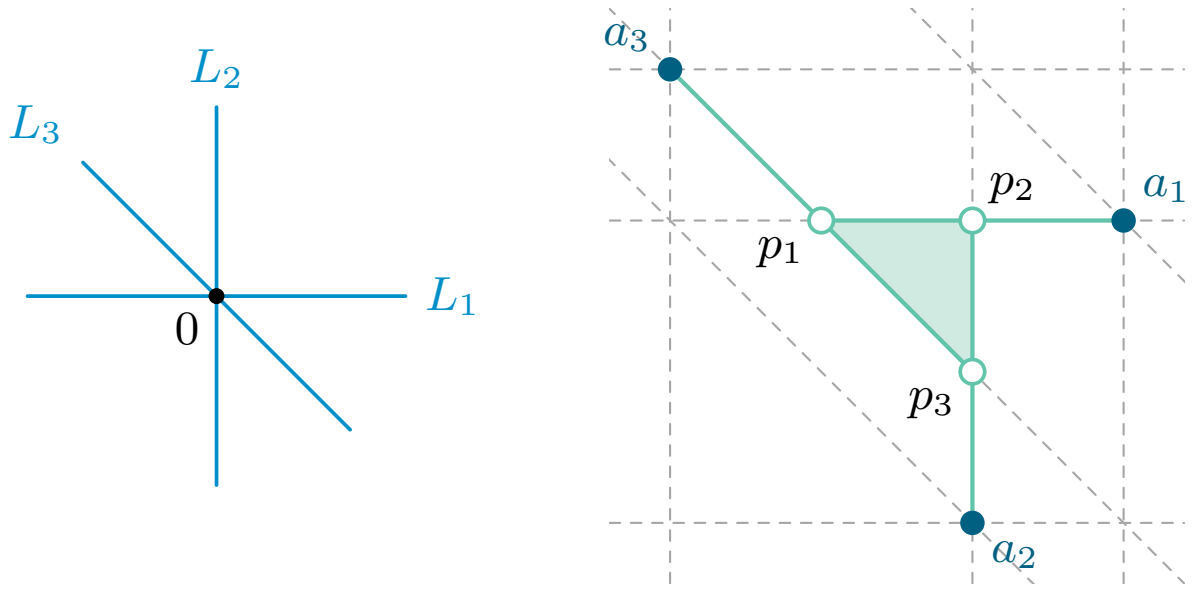

Geometrically, the points $p_i=p+\sum_{j=1}^{i-1}v_j$, for $i\in[k]$, form a closed polygonal path whose edges are $D$-segments. Each $a_i$ lies on the ray from $p_i$ through $p_{i+1}$, strictly beyond $p_{i+1}$, where $p_{k+1}=p_1$. See \cref{fig:T3} to visualize a $T_3$ configuration.
We also allow for a degenerate $T_3$ configuration, in which the triangle with vertices $p_1,p_2,p_3$ collapses to a point. More precisely, we say that $A=\{a_1,a_2,a_3\}$ forms a \emph{degenerate $T_3$ configuration} if there exists $p\in\int\conv A$ such that $a_i-p\in D$ for every $i\in[3]$.

The two forbidden patterns in \cref{thm:AM_separable_patterns} describe $T_4$ configurations and $T_3$ configurations, respectively. More precisely, we have the following statements.
\begin{lemma}\label{lemma:T3_pattern}
Let $A=\{a_1,a_2,a_3\}\subset\R^2$ be in general position with respect to the one-dimensional cone $D$, and let $\Pi$ be its associated sequence of permutations. Then $A$ forms a $T_3$ configuration with respect to $D$ if and only if some three rows of $\Pi$ form a pattern equivalent to $\sigma_3$.
\end{lemma}

\begin{proof}
    Observe that three rows of $\Pi$ form a pattern equivalent to $\sigma_3$ if and only if each point of $A$ occupies the middle position in exactly one of the three corresponding orderings. Equivalently, there exist three distinct lines $L_{r_1},L_{r_2},L_{r_3}\subset D$ such that each line $H_i=a_i+L_{r_i}$ strictly separates the other two points of $A$.

    Suppose first that $A$ forms a possibly degenerate $T_3$ configuration. In the nondegenerate case, the line containing each edge of the triangle with vertices $p_1,p_2,p_3$ strictly separates the other two points of $A$. In the degenerate case, the same holds since $p=p_1=p_2=p_3\in\int\conv A$.

    Conversely, consider three such lines $H_1,H_2,H_3$ as above. Since each $H_i$ intersects the relative interior of the edge of $\conv A$ opposite to $a_i$, their pairwise intersections lie in $\int\conv A$. If the three lines intersect in a common point, we obtain a degenerate $T_3$ configuration. Otherwise, they form a triangle and $A$ forms a nondegenerate $T_3$ configuration.
\end{proof}

We now turn to the second forbidden pattern, which corresponds to $T_4$ configurations involving only two directions.

\begin{lemma}\label{lemma:T4_pattern}
Let $A=\{a_1,a_2,a_3,a_4\}\subset\R^2$ be in general position with respect to the one-dimensional cone $D$, and let $\Pi$ be its associated sequence of permutations. Then $A$ forms a $T_4$ configuration with respect to $L_r\cup L_s$ if and only if the rows of $\Pi$ corresponding to $\ell_r$ and $\ell_s$ form a pattern equivalent to $\sigma_4$.
\end{lemma}
\begin{proof}
Without loss of generality, let $\ell_r = x$ and $\ell_s = y$ be the coordinates on $\R^2$. Write $a_i=(x_i,y_i)$ and label the points so that $x_1<x_2<x_3<x_4$. Up to reversing the sign of $\ell_s$, we may assume that $y_1<y_4$. With these assumptions, the two rows of $\Pi$ form a pattern equivalent to $\sigma_4$ if and only if $y_3<y_1<y_4<y_2$.

Suppose first that $A$ forms a $T_4$ configuration with respect to $L_r\cup L_s$. By general position, no two consecutive vectors in its defining representation are parallel. Hence, the corresponding polygonal path is the boundary of an axis-parallel rectangle. The leftmost and rightmost points $a_1$ and $a_4$ lie on the extensions of the bottom and top sides, respectively, since $y_1<y_4$. Thus, $a_2$ lies above the top left vertex of the filled rectangle and $a_3$ below its bottom right vertex. This gives $y_3<y_1<y_4<y_2$.

Conversely, suppose that $y_3<y_1<y_4<y_2$. The boundary of the rectangle $[x_2,x_3]\times[y_1,y_4]$ gives a $T_4$ configuration with the points $a_2,a_4,a_3,a_1$, in this order.
\end{proof}

We conclude this section with a consequence of the geometric interpretation of the forbidden patterns.

\begin{corollary}\label{cor:patterns_connected}
Let $A\subset\R^2$ be a finite set in general position with respect to the one-dimensional cone $D$, and let $\Pi$ be its associated sequence of permutations. If $B\subset A$ consists of the points corresponding to the columns of a pattern equivalent to $\sigma_3$ or $\sigma_4$, then $\conv_D B$ is connected.
\end{corollary}
\begin{proof}
By \cref{lemma:T3_pattern,lemma:T4_pattern}, the set $B=\{a_1,\dots,a_k\}$ forms a $T_k$ configuration, with $k\in\{3,4\}$. Suppose first that the configuration is nondegenerate. Let $f$ be a $D$-convex function and choose $i$ such that $f(p_{i+1})=\max_{j\in[k]}f(p_j)$. By convexity along $v_i$,
\[
f(p_{i+1})\leq\left(1-\frac{1}{\alpha_i}\right)f(p_i)+\frac{1}{\alpha_i}f(a_i),
\]
and hence $\max_{j\in[k]}f(p_j)\leq\max_{a\in B}f(a)$. Thus, all $p_j$ belong to $\conv_D B$, which therefore contains the connected set $\bigcup_{j=1}^k[p_j,a_j]$ containing $B$. The claim follows from \cref{lemma:union_connected_comp}.

Suppose now that $B$ forms a degenerate $T_3$ configuration with center $p$. Replace $a_1$ by $a_1+\varepsilon(a_2-p)$. For sufficiently small $\varepsilon>0$, the orderings of the three points remain unchanged, while the three lines in the proof of \cref{lemma:T3_pattern} no longer have a common intersection. We thus obtain a nondegenerate $T_3$ configuration with $p$ as one of the vertices of the corresponding triangle. By the previous argument, for every $D$-convex function $f$,
\[
f(p)\leq\max\{f(a_1+\varepsilon(a_2-p)),f(a_2),f(a_3)\}.
\]
Since $f$ is continuous along the direction $a_2-p\in D$, letting $\varepsilon$ tend to zero gives $p\in\conv_D B$. The claim follows as above.
\end{proof}

Notice that the first part of the proof shows that the $D$-convex hull of any $T_k$ configuration is connected. In particular, if $A$ is a $T_4$ configuration in general position containing no (possibly degenerate) $T_3$ configuration, then by \cref{cor:forbidden_patterns,lemma:T3_pattern} the associated sequence of permutations must contain a pattern equivalent to $\sigma_4$. Hence, by \cref{lemma:T4_pattern}, $A$ admits a representation as a $T_4$ configuration involving only two directions.

\section{Semialgebraic planar cones}\label{sec:filled_cone_to_boundary}

We now relate cones with two-dimensional sectors to cones consisting of finitely many directions, by proving the left equality in \cref{thm:main_adapted_cone_lamination}. Given a finite set $A$, we construct an adapted cone, starting from $\partial D$ and adding the rays determined by those pairs of points of $A$ that form $D$-segments. The resulting cone depends on $A$.
\begin{definition}
Let $D\subset\R^2$ be a closed origin-symmetric semialgebraic cone, and let $A\subset\R^2$ be finite. The $A$-adapted $D$-cone is
\[
D_A = \partial D \;\cup\! \bigcup_{\substack{a,b\in A,\\ b-a\in D}} \R(b-a).
\]
\end{definition}

Since $D$ is origin-symmetric, adding the line $\R(b-a)$ amounts to adding the two opposite rays determined by $a$ and $b$. Thus $D_A$ consists of finitely many lines and satisfies
\[
\partial D\subset D_A\subset D.
\]
The additional directions are precisely those lying in the interior of $D$ that occur as directions of segments between points of $A$. 

Following \cite[Section 1]{FraMat09:DHullsPlane}, let $A\subset\R^2$ be finite and let $D = \cup_{i=1}^m L_i$. A \emph{$(D,A)$-line} is an affine line with direction in $D$ passing through a point of $A$. These lines define a finite arrangement in $\R^2$, whose faces are its vertices, open edges, and open two-dimensional cells. A \emph{$(D,A)$-polygon} is a union of closures of faces of this arrangement. Such a polygon need not be connected or two-dimensional, and may contain isolated segments or points. Recall also the notation
\[
f_+ = \max \{ f, 0 \}
\]
for any real-valued function $f$.

\begin{proof}[Proof of \cref{thm:main_adapted_cone_lamination}(i)]
Since $D_A\subset D$, every $D$-convex function is $D_A$-convex, and therefore
\[
\conv_{D_A} A\subset\conv_D A.
\]
For the reverse inclusion, we adapt the cutting algorithm of \cite{FraMat09:DHullsPlane}, maintaining functional $D$-convexity at every step. Without loss of generality, assume that $D_A$ spans $\R^2$, otherwise the claim follows trivially.

Consider the finite arrangement of all lines through points of $A$ with directions in $D_A$. Choose a bounded convex $(D_A,A)$-polygon $B_0$ containing $A$. In particular, by construction $B_0$ is $D$-convex.
We will construct a decreasing sequence of bounded $(D_A,A)$-polygons containing $A$, each of which is $D$-convex, by removing \emph{convex vertices} outside $A$. Here, a convex vertex of $B$ is a point $p\in B$ admitting a closed halfplane $H$ through $p$ and a neighborhood $U$ such that
\[
B\cap U\cap H=\{p\}.
\]
We use the Cutter Lemma \cite[Lemma 3.1]{FraMat09:DHullsPlane}. In our setting, it says that if $B$ is compact and $D$-convex, $T$ is closed, and $\R^2\setminus\operatorname{int}T$ is the zero set of a nonnegative $D$-convex function, then
\[
B\setminus\bigl(R\cap\operatorname{int}T\bigr)
\]
is $D$-convex whenever $R$ is a connected component of $B\cap T$, at positive distance from the other components. For the polygonal sets considered below, this distance condition holds automatically.
Let $B$ be a current polygon and let $p\notin A$ be a convex vertex. We distinguish two cases.

\noindent\emph{\underline{Case 1}: there is a locally supporting halfplane whose boundary direction is outside $D$.}
Choose such a halfplane $H$, with $p\in\partial H$ and $B\cap U\cap H=\{p\}$. Set
\[
C=\cone\{v\in D:p+v\in\operatorname{int}H\},
\qquad
T_0=p+C,
\]
as displayed in \cref{fig:cutters}, left.
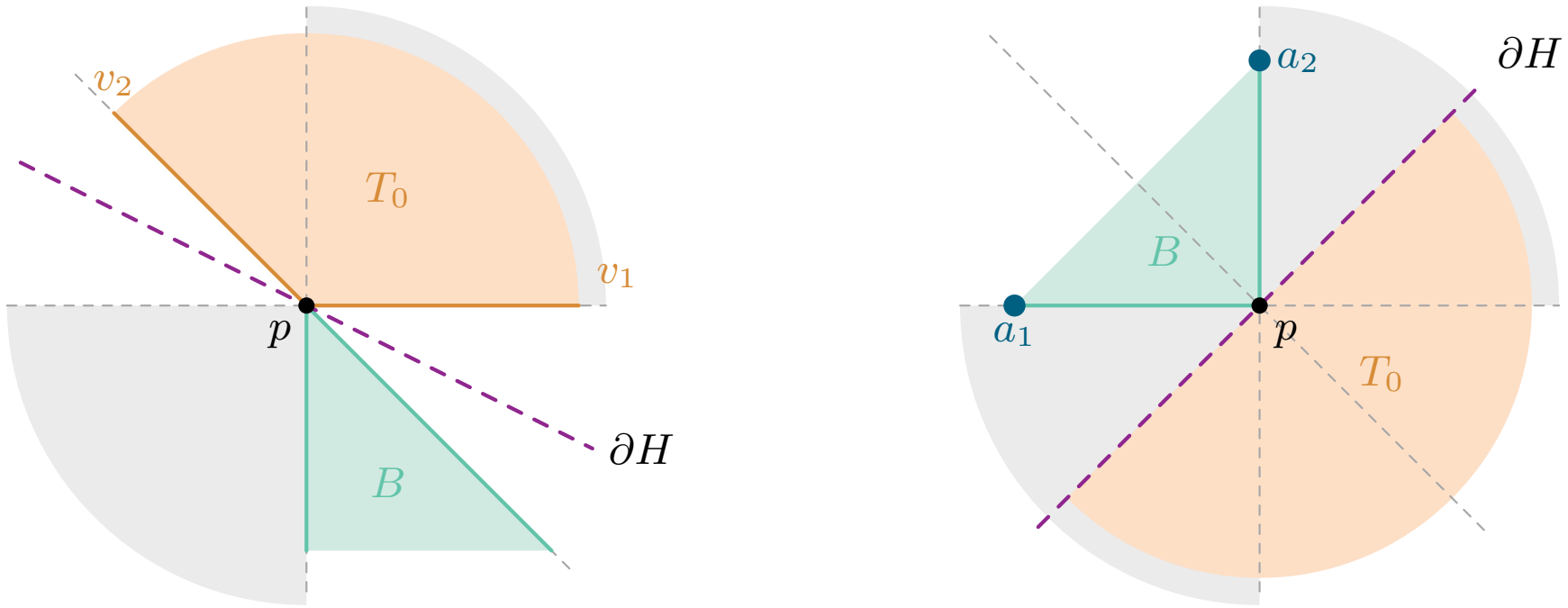
\begin{figure}[ht]
    \centering
    \begin{tikzpicture}[geometry]
\begin{scope}[xshift=-3.5cm]
    \path[fill=black,fill opacity=0.08]
        (0,0) -- (0:2.2)
        arc[start angle=0,end angle=90,radius=2.2] -- cycle;
    \path[fill=black,fill opacity=0.08]
        (0,0) -- (180:2.2)
        arc[start angle=180,end angle=270,radius=2.2] -- cycle;
    
    \path[fill=geomCutterFill] (0,0) -- (0:2)
        arc[start angle=0,end angle=135,radius=2] -- cycle;
    \path[fill=geomFill] (0,-1.8) -- (0,0) -- (1.8,-1.8) -- cycle;

    \draw[arrangement] (-2.2,0) -- (2.2,0);
    \draw[arrangement] (0,-2.1) -- (0,2.2);
    \draw[arrangement] (135:2.4) -- (315:2.8);

    \draw[geomOrange,line width=0.8pt] (0,0) -- (0:2)
        node[geomOrange,above right] {$v_1$};
    \draw[geomOrange,line width=0.8pt] (0,0) -- (135:2)
        node[geomOrange,above] {$v_2$};

    \draw[geomInk,line width=0.8pt]
        (0,-1.8) -- (0,0) -- (1.8,-1.8);

    \draw[geomDA,dashed,line width=0.8pt]
        (-2.1,1.05) -- (2.1,-1.05)
        node[geom label,right] {$\partial H$};

    \node[geomOrange] at (0.6,0.85) {$T_0$};
    \node[geomInk] at (0.6,-1.3) {$B$};

    \fill[black] (0,0) circle (1.7pt);
    \node[geom label,below left] at (0,0) {$p$};
\end{scope}

\begin{scope}[xshift=3.5cm]  
    \path[fill=black,fill opacity=0.08]
    (0,0) -- (0:2.2)
    arc[start angle=0,end angle=90,radius=2.2] -- cycle;
    \path[fill=black,fill opacity=0.08]
        (0,0) -- (180:2.2)
        arc[start angle=180,end angle=270,radius=2.2] -- cycle;
        
    \path[fill=geomCutterFill] (0,0) -- (225:2)
        arc[start angle=225,end angle=405,radius=2] -- cycle;
    \path[fill=geomFill] (-1.8,0) -- (0,0) -- (0,1.8) -- cycle;

    \draw[arrangement] (-2.2,0) -- (2.2,0);
    \draw[arrangement] (0,-2.1) -- (0,2.2);
    \draw[arrangement] (135:2.8) -- (315:2.4);

    \draw[geomInk,line width=0.8pt]
        (-1.8,0) -- (0,0) -- (0,1.8);

    \draw[geomDA,dashed,line width=0.8pt]
        (225:2.3) -- (45:2.3)
        node[geom label,above right] {$\partial H$};

    \node[geomOrange] at (0.9,-0.5) {$T_0$};
    \node[geomInk] at (-0.7,0.4) {$B$};

    \node[A point] at (-1.8,0) {};
    \node[A point] at (0,1.8) {};
    \node[geomA,below] at (-1.8,0) {$a_1$};
    \node[geomA,right] at (0,1.8) {$a_2$};

    \fill[black] (0,0) circle (1.7pt);
    \node[geom label,below right] at (0,0) {$p$};
\end{scope}
\end{tikzpicture}
    \caption{The two types of cutter from the proof of \cref{thm:main_adapted_cone_lamination} $(i)$, with respect to the cone $D$ from \cref{fig:cone}. $D+p$ is shown in gray; the initial cutter $T_0$ in orange; the $(D_A,A)$-polygon $B$ in green.}
    \label{fig:cutters}
\end{figure}
Since $D$ is closed and the direction of $\partial H$ is outside $D$, the cone $C$ is a closed convex sector of angle strictly less than $\pi$. Its two boundary rays lie in $\partial D$, hence in $D_A$. Consequently,
\[
C=\cone\{v\in D_A:p+v\in\operatorname{int}H\}.
\]
Thus $T_0$ is also a cutter for the finite-direction algorithm associated to $D_A$. Let $n_1,n_2$ be inward normals to the boundary rays of $C$. Origin symmetry gives $D\subset C\cup(-C)$, so
\[
\langle d,n_1 \rangle \langle d,n_2 \rangle \geq 0 \qquad \text{for every }d \in D.
\]
It follows that for every $q\in\R^2$, the function
\[
f_q(x)=\langle x-q,n_1\rangle_+\langle x-q,n_2\rangle_+,
\]
is $D$-convex. Indeed, on a line with direction $d\in D$, the two affine factors have slopes of the same sign, and their positive parts have a convex product. If one slope vanishes, the product is a nonnegative constant multiple of the positive part of an affine function.

We now translate $T_0$ to fix its boundary on arrangement lines, following \cite[Section 2]{FraMat09:DHullsPlane}. Let $v_1,v_2$ generate the two boundary rays of $C$, so that $T_0=p+\{\lambda_1v_1+\lambda_2v_2 \mid \lambda_1,\lambda_2\geq0\}$. First, translate $T_0$ in the direction $-v_1$ until it encounters a new point of $A$. More precisely, set
\[
\alpha_1=\min\{t>0 \mid (T_0-tv_1)\cap A\neq T_0\cap A\},
\]
with $\alpha_1=\infty$ if the set is empty, and define
\[
T_1=
\begin{cases}
T_0-\alpha_1 v_1,&\alpha_1<\infty,\\[1mm]
\displaystyle\bigcup_{t\geq0}(T_0-tv_1),&\alpha_1=\infty.
\end{cases}
\]
In the second case, $T_1$ is a halfplane. Next, translate $T_1$ in the direction $-v_2$ until it encounters a new point of $A$. Set
\[
\alpha_2=\min\{t>0:(T_1-tv_2)\cap A\neq T_1\cap A\},
\]
again taking $\alpha_2=\infty$ if the set is empty, and define
\[
T=
\begin{cases}
T_1-\alpha_2 v_2,&\alpha_2<\infty,\\[1mm]
\displaystyle\bigcup_{t\geq0}(T_1-tv_2),&\alpha_2=\infty.
\end{cases}
\]
By construction, every boundary line of $T$ has direction in $D_A$ and passes through a point of $A$.

If both $\alpha_i$ are finite, then $T=T_0-\alpha_1 v_1-\alpha_2 v_2$. If exactly one is infinite, $T$ is a halfplane; if both are infinite, $T=\R^2$. In any case, $p\in\operatorname{int}T$.
In each case, $\R^2\setminus\operatorname{int}T$ is the zero set of a nonnegative $D$-convex function. If $T=q+C$ is a sector, use $f_q$, where $q=p-\alpha_1 v_1-\alpha_2 v_2$ is its vertex. If $T=\{x \mid h(x)\geq0\}$ is a halfplane, with $h$ affine, use $h_+$. If $T=\R^2$, use the constant function $1$.

Let $R$ be the connected component of $B\cap T$ containing $p$, and set
\[
B'=B\setminus\bigl(R\cap\operatorname{int}T\bigr).
\]
It is a $(D_A,A)$-polygon. Moreover, by the stopping rule for the translations, no point of $A$ encountered by the cutter lies in its final interior. Indeed, each such point lies on a boundary line where a translation stops, and the second translation preserves the boundary line fixed by the first. Thus, since $B\cap\partial T_0=\{p\}$, we have that $A \subset B'$.
The Cutter Lemma, now applied with direction set $D$, shows that $B'$ is $D$-convex. Moreover, $p$ has been removed.

\noindent\emph{\underline{Case 2}: every locally supporting line at $p$ has direction in $D$.}
We first find such a line whose direction belongs to $D_A$.
Since $B$ is a $(D_A,A)$-polygon, the two extreme boundary rays of $B$ at $p$ lie on arrangement lines. Choose points $a_1,a_2\in A$ on these lines. By $D_A$-convexity, $[p,a_1]$ and $[p,a_2]$ belong to $B$. The line through $p$ parallel to $a_2-a_1$ therefore locally supports $B$. By the assumption of Case 2, its direction belongs to $D$, and hence to $D_A$ by the definition of $D_A$.

Choose a unit normal vector $h$ to $a_2-a_1$, oriented so that, for a neighborhood $U$ of $p$,
\[
B\cap U\subset\{x:\langle h,x-p\rangle\leq0\},
\qquad
B\cap U\cap\{x:\langle h,x-p\rangle=0\}=\{p\},
\]
and set $T_0=\{x:\langle h,x-p\rangle\geq0\}$ as in \cref{fig:cutters}, right. 
Because the direction $a_2-a_1$ belongs to $D_A$, convexity along that direction implies
\[
B\cap\{x:\langle h,x-p\rangle=0\}=\{p\}.
\]
Together with the local supporting property, this shows that the connected component of $B$ containing $p$ is contained in $\{x:\langle h,x-p\rangle\leq0\}$.
Since $\langle h,a_1-p\rangle,\langle h,a_2-p\rangle<0$, the value
\[
t=\max\{\langle h,a-p\rangle:a\in A,\ \langle h,a-p\rangle<0\}
\]
is well defined and strictly negative. Set
\[
T=T_0+th=\{x:\langle h,x-p\rangle\geq t\},
\]
and let $R$ be the connected component of $B\cap T$ containing $p$. Every point $a\in A\cap R$ satisfies $\langle h,a-p\rangle<0$, since $p\notin A$, and hence $\langle h,a-p\rangle\leq t$. Therefore
\[
A\cap R\cap\operatorname{int}T=\emptyset.
\]
The boundary of $T$ passes through a point of $A$ and has direction in $D_A$, so it is an arrangement line. Consequently,
\[
B'=B\setminus\bigl(R\cap\operatorname{int}T\bigr)
\]
is again a $(D_A,A)$-polygon containing $A$. Since $\R^2\setminus\operatorname{int}T$ is the zero set of the convex function $x\mapsto(\langle h,x-p\rangle-t)_+$, the Cutter Lemma shows that $B'$ is $D$-convex. Finally, $t<0$ implies $p\in\operatorname{int}T$, so $p$ has been removed.

\medskip
In both cases, we obtain a strictly smaller bounded $(D_A,A)$-polygon containing $A$ and preserving $D$-convexity. The arrangement has finitely many faces, and each polygon is a union of their closures. Thus, the process terminates after finitely many steps.
Let $B_*$ be the final polygon. Every convex vertex of $B_*$ belongs to $A$. Since $B_*$ is $D_A$-convex, \cite[Lemma 2.2]{FraMat09:DHullsPlane} gives
\[
B_*=\conv_{D_A} A.
\]
On the other hand, $B_*$ is $D$-convex and contains $A$, so
\[
\conv_D A\subset B_*=\conv_{D_A} A.
\]
Together with the first inclusion, this proves the claim.
\end{proof}

\begin{example}\label{ex:D_convex_hull_6points}
    Let $D=\{(x,y)\in\R^2:xy\geq 0\}
\cup \{(x,y)\in\R^2:x+y=0\}$ and consider the six point set 
\[
A=\{(0,0), (4.5, 1.5), (3, -0.5), (1.5, -2.5), (3,-3.5), (-1.5, -2)\}
\]
displayed in \cref{fig:adapted_cone}, right.
The boundary of $D$ consists of three lines given by 
$\{x=0\}$, $\{y =0\}$, and $\{x + y =0\}$. 
To construct the $A$-adapted $D$-cone, we add to $\partial D$ the directions determined by pairs of points $a,b\in A$ for which $b-a \in D$. Accordingly, our cone $D_A$ adds four new directions as illustrated in \cref{fig:adapted_cone}, right:
\[
D_A=\partial D\cup \bigcup_{s\in\{\frac13,\frac7{12},\frac43,\frac{10}{3}\}} \{(x,y)\in\mathbb{R}^2:y=sx\}.
\]
By \cref{thm:main_adapted_cone_lamination} (i), the green polygonal shape coincides with the $D$-convex hull of $A$.
    \begin{figure}[ht]
        \centering
        \begin{tikzpicture}[geometry]
    \begin{scope}[xshift=-5cm,yshift=-1cm]
        \path[fill=geomDFill] (0,0) -- (0:2)
            arc[start angle=0,end angle=90,radius=2] -- cycle;
        \path[fill=geomDFill] (0,0) -- (180:2)
            arc[start angle=180,end angle=270,radius=2] -- cycle;

        \draw[geomD,line width=0.7pt] (-2,0) -- (2,0);
        \draw[geomD,line width=0.7pt] (0,-2) -- (0,2);
        \draw[geomD,line width=0.7pt] (135:2) -- (315:2);

        \foreach \slope in {1/3,7/12,4/3,10/3} {
            \pgfmathsetmacro{\ang}{atan(\slope)}
            \draw[adapted directions]
                ({\ang+180}:2) -- (\ang:2);
        }

        \fill[black] (0,0) circle (1.5pt);
        \node[geom label,below right] at (0,0) {$0$};
    \end{scope}
    
    \coordinate (a1) at (0,0);
    \coordinate (a2) at (4.5,1.5);
    \coordinate (a3) at (3,-0.5);
    \coordinate (a4) at (1.5,-2.5);
    \coordinate (a5) at (3,-3.5);
    \coordinate (a6) at (-1.5,-2);

    \path[fill=geomFill]
        (a1) -- (a2) -- (a5) -- (2,-2.5)
        -- (a4) -- (1,-2) -- (a6) -- cycle;

    \begin{scope}
        \clip (-1.9,-3.9) rectangle (4.9,1.9);

        \foreach \x in {-1.5,0,1.5,3,4.5}
            \draw[arrangement] (\x,-3.9) -- (\x,1.9);

        \foreach \y in {-3.5,-2.5,-2,-0.5,0,1.5}
            \draw[arrangement] (-1.9,\y) -- (4.9,\y);

        \foreach \s in {-3.5,-1,-0.5,0,2.5,6}
            \draw[arrangement]
                (-1.9,{\s+1.9}) -- (4.9,{\s-4.9});

        \begin{scope}[every path/.style={arrangement}]
            \foreach \b in {0,-1.5,-3,-4.5}
                \draw (-1.9,{-1.9/3+\b}) -- (4.9,{4.9/3+\b});

            \foreach \b in {0,-1.125,-2.25,-3.375,-5.25}
                \draw (-1.9,{-1.9*7/12+\b}) -- (4.9,{4.9*7/12+\b});

            \foreach \b in {0,-4.5,-7.5}
                \draw (-1.9,{-1.9*4/3+\b}) -- (4.9,{4.9*4/3+\b});

            \foreach \b in {0,-13.5,-10.5,-7.5,3}
                \draw (-1.9,{-1.9*10/3+\b}) -- (4.9,{4.9*10/3+\b});
        \end{scope}
    \end{scope}

    \draw[geomInk,line width=0.8pt]
        (a1) -- (a2) -- (a5) -- (2,-2.5)
        -- (a4) -- (1,-2) -- (a6) -- cycle;

    \foreach \i in {1,...,6}
        \node[A point] at (a\i) {};
\end{tikzpicture}
        \caption{The construction of $D_A$ in \cref{ex:D_convex_hull_6points}. Left: $D$ in blue and the additional directions of $D_A$ in violet. Right: $\conv_D A$ in green over the arrangement of $(D_A,A)$-lines.}
        \label{fig:adapted_cone}
    \end{figure}
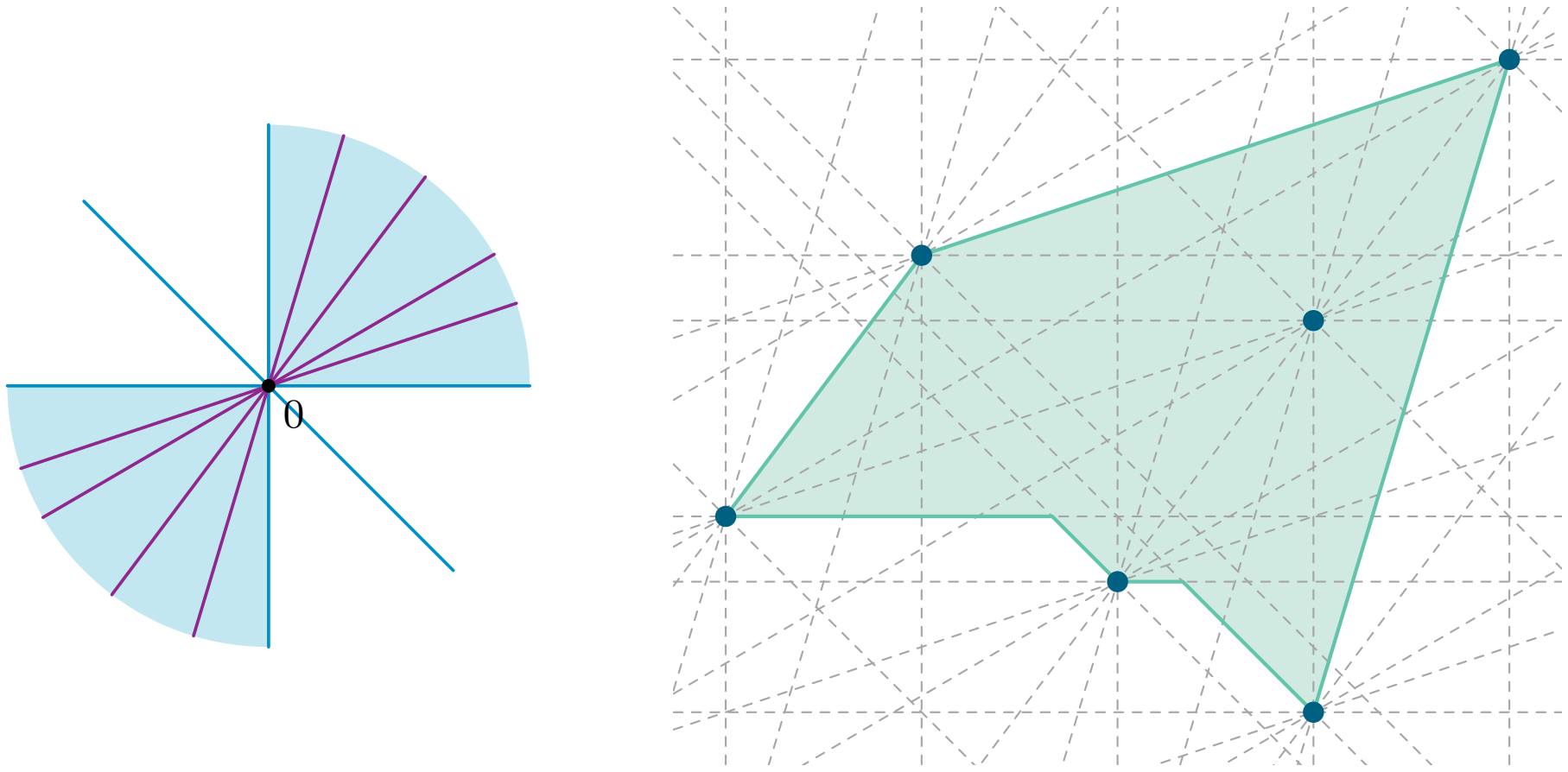
\end{example}

\section{Connections to lamination}\label{sec:lamination}

The aim of this section is to prove the second equality in \cref{thm:main_adapted_cone_lamination}. 
We begin by relating the $D$-convex hull with the lamination hull under connectedness assumptions. 
\begin{lemma}\label{lemma:one_step_lamination}
Let $S\subset\R^2$ be compact and connected, and let $D=\bigcup_{i=1}^m L_i$ be a union of lines. Then
\[
\conv_D S=S^{(D,1)}.
\]
\end{lemma}

\begin{proof}
The inclusion $S^{(D,1)}\subset\conv_D S$ follows from convexity along the directions in $D$. For the reverse inclusion, let $p\notin S^{(D,1)}$. After translating, assume that $p=0$. In particular, $0\notin S$.

Consider the possibly non-convex cone
\[
S'=\{\lambda x:\lambda\geq0,\ x\in S\}.
\]
Since $S$ is compact, connected, and does not contain the origin, $S'$ is closed and its directions form a connected arc. For each $i\in[m]$, at most one of the rays $L_i^+$ and $L_i^-$ is contained in $S'$; otherwise a $D$-segment with endpoints in $S$ would contain the origin.
Since the directions outside $S'$ form an open arc containing at least one ray of each $L_i$, we can choose $m$ consecutive rays in this arc, one from each line. Their angular span is strictly less than $\pi$, so their convex conic hull $T$ is disjoint from $S$ and is a pointed two-dimensional cone.
After an invertible linear change of coordinates, we may assume that
\[
T=\{(x,y)\in\R^2:x\geq0,\ y\geq0\}.
\]
Since $S$ is compact and disjoint from $T$, for sufficiently small $\varepsilon>0$ we also have $S\cap\bigl(T-(\varepsilon,\varepsilon)\bigr)=\emptyset$. 
Define
\[
f(x,y)=(x+\varepsilon)_+(y+\varepsilon)_+.
\]
Then $f$ vanishes on $S$ and $f(0)=\varepsilon^2>0$.
Moreover, $f$ is $D$-convex precisely because $D\subset T \cup (-T)$. 
Thus $f$ separates the origin from $S$, proving that $0\notin\conv_D S$.
\end{proof}

\begin{proof}[Proof of \cref{thm:main_adapted_cone_lamination}(ii)]
    By \cref{lemma:union_connected_comp}, it is enough to prove the case $\conv_{D} A$ connected. 
    
    We claim that $(\conv_{\partial D} A)^{(D,1)}$ is connected. First, notice that the lamination procedure decreases the number of connected components: for every $B\subset \R^2$, the number of connected components of $B^{(D,1)}$ is less or equal to the number of connected components of $B$. Hence it is enough to consider the case when $\conv_{\partial D}A$ is disconnected. Moreover, the cases $D$ is a line and $D=\R^2$ are immediate, so assume also that $\partial D$ consists of finitely many lines spanning $\R^2$.

    By \cite[Theorem 1.1]{FraMat09:DHullsPlane}, $\conv_{\partial D}A$ is a bounded $(\partial D,A)$-polygon. In particular, it has finitely many connected components, each meeting $A$ by \cref{lemma:union_connected_comp}.
    For each line $L_i\subset \partial D$, consider an associated linear function $\ell_i$. The images of the connected components under $\ell_i$ are disjoint compact intervals. Otherwise, two different components would contain points joined by a $\partial D$-segment, contradicting $\partial D$-convexity. Thus the functions $\ell_i$ induce orderings of the components.

    These orderings form a separable sequence of permutations. Indeed, choose one representative from each component. By \cref{thm:AM_separable_patterns,cor:patterns_connected}, a forbidden pattern $\sigma_3$ or $\sigma_4$ would give a connected $\partial D$-convex hull joining representatives of different components, which is impossible since this hull is contained in $\conv_{\partial D}A$.
    A first splitting of this separable sequence partitions the components into two nonempty groups. Write $C_1,C_2$ for their unions. For every boundary linear function $\ell_i$, either
    \[
    \max_{C_1}\ell_i<\min_{C_2}\ell_i
    \qquad\text{or}\qquad
    \max_{C_2}\ell_i<\min_{C_1}\ell_i.
    \]
    Consequently, all differences $p-q$, with $p\in C_1$ and $q\in C_2$, lie in the same sector of $\R^2\setminus\partial D$.

    If this sector is contained in $D$ we are done. Indeed, every segment joining a point in $C_1$ to a point in $C_2$ is a $D$-segment. The union of these segments contains $\conv_{\partial D}A$ and every other segment in $(\conv_{\partial D}A)^{(D,1)}$ meets $\conv_{\partial D}A$, so the conclusion follows.
    Otherwise, this sector is disjoint from $D$ and equals one of $\Sigma_i^+,\Sigma_i^-$ for some $i\in[m]\setminus J$. After exchanging $C_1,C_2$ if necessary, assume that it is $\Sigma_i^+$. Choose signs of the boundary linear functions so that
    \[
    \Sigma_i^+=\{v\mid\ell_i(v)>0,\ \ell_{i+1}(v)>0\}.
    \]
    The strict separation inequalities allow us to choose $p\in\R^2$ such that
    \[
    C_1\subset p+\Sigma_i^+,
    \qquad
    C_2\subset p+\Sigma_i^-.
    \]
    Since $\Sigma_i^+\cup\Sigma_i^-$ is disjoint from $D$, we have $\ell_i(d)\ell_{i+1}(d)\leq0$ for every $d\in D$. Hence the function sending $x$ to 
    \[
    -\ell_i(x-p)\ell_{i+1}(x-p)
    \]
    is $D$-convex. Moreover, $\ell_i(x-p)\ell_{i+1}(x-p)>0$ on the compact set $\conv_{\partial D}A$. For sufficiently small $\delta>0$, the nonnegative $D$-convex function
    \[
    f(x)=\bigl(\delta-\ell_i(x-p)\ell_{i+1}(x-p)\bigr)_+
    \]
    therefore vanishes on $\conv_{\partial D}A$, and in particular on $A$. It follows that
    \[
    \conv_D A\subset
    \{x \mid \ell_i(x-p)\ell_{i+1}(x-p)\geq\delta\}.
    \]
    The set on the right has two components, one in $p+\Sigma_i^+$ and one in $p+\Sigma_i^-$. Both contain points of $A$, since each of $C_1,C_2$ meets $A$. This contradicts connectedness of $\conv_D A$ and proves that $(\conv_{\partial D} A)^{(D,1)}$ is connected.

    By \cref{lemma:one_step_lamination}, denoting $S=(\conv_{\partial D} A)^{(D,1)}$ we conclude that 
    \[
    \conv_D A = \conv_D S = \conv_{D_A} S \subset S^{(D_A,1)} \subset (\conv_{\partial D} A)^{(D,2)} \subset \conv_D A. \qedhere
    \]
\end{proof}

In the following example we show that one lamination is not enough, two are really necessary.
\begin{example}\label{ex:2laminations_necessary}
    Let $D= \{(x,y) \in \R^2: xy \ge 0\}$ whose boundary is the union of the two coordinate axes and $A = \{(0,0), (1,2), (2,1)\}$.
    These points have distinct $x$ and $y$-coordinates and $\conv_{\partial D} A = A$. Performing the first lamination step gives
    \[
    A^{(D,1)} = [(0,0), (1,2)] \cup[(0,0),(2,1)].
    \]
    Indeed, the segment joining $(1,2)$ and $(2,1)$ is not a $D$-segment. However, note that $(1,2)$ and $(1,\frac12)$ belong to $A^{(D,1)}$ and are joined by a $D$-segment. For every $t\in[0,1]$, the vertical and horizontal segments $[(t,t/2),(t,2t)]$ and $[(t/2,t),(2t,t)]$ have vertices in $A^{(D,1)}$ and directions in $D$. Their union over $t\in[0,1]$ gives
    \[
    P=\conv\{(0,0),(1,2),(1,1)\} \cup \conv\{(0,0),(1,1),(2,1)\}\subset A^{(D,2)}.
    \]
    Conversely, every $D$-segment with vertices in $A^{(D,1)}$ lies in $\conv A$. Since its vertices are comparable with respect to the coordinatewise order, and no point of $A^{(D,1)}$ has both coordinates strictly greater than $1$, every such segment is disjoint from the open quadrant $\{x>1,y>1\}$. Therefore,
    \[
    A^{(D,2)} \subset \conv A\cap \bigl(\{x\leq 1\}\cup\{y\leq 1\}\bigr) =P.
    \]
    Thus, $A^{(D,2)}=P$ and by \cref{thm:main_adapted_cone_lamination}, $(ii)$, we have
    \[
    (\conv_{\partial D}A)^{(D,1)} \subsetneq (\conv_{\partial D}A)^{(D,2)} =\conv_D A.
    \]
    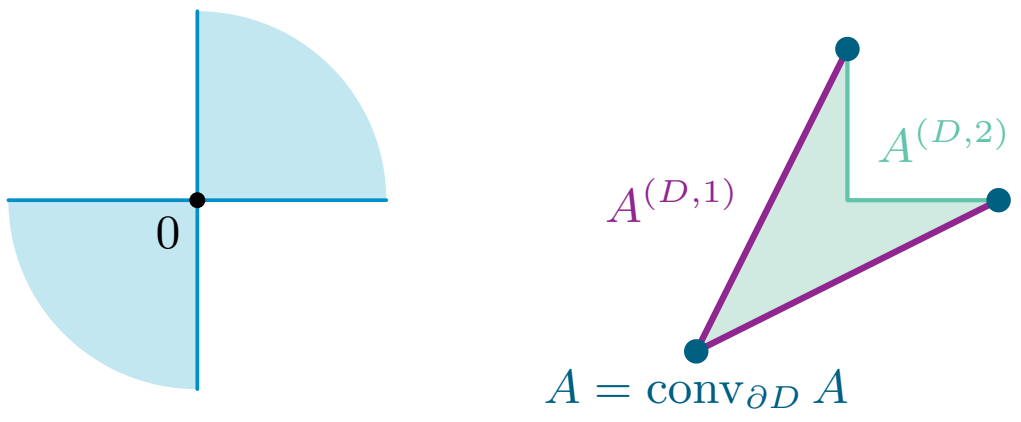
\begin{figure}[ht]
        \centering
        \begin{tikzpicture}[geometry]
    \begin{scope}
        \path[fill=geomDFill] (0,0) -- (0:1.25)
            arc (0:90:1.25) -- cycle;
        \path[fill=geomDFill] (0,0) -- (180:1.25)
            arc (180:270:1.25) -- cycle;

        \draw[geomD,line width=0.7pt] (-1.25,0) -- (1.25,0);
        \draw[geomD,line width=0.7pt] (0,-1.25) -- (0,1.25);

        \fill[black] (0,0) circle (1.5pt);
        \node[geom label,below left] at (0,0) {$0$};
    \end{scope}

    \begin{scope}[xshift=3.3cm,yshift=-1cm]
        \coordinate (a1) at (0,0);
        \coordinate (a2) at (1,2);
        \coordinate (a3) at (2,1);

        \path[hull] (a1) -- (a3) -- (1,1) -- (a2) -- cycle;

        \draw[geomDA,line width=1.2pt] (a2) -- (a1) -- (a3);

        \foreach \i in {1,2,3}
            \node[A point] at (a\i) {};
            
        \node[geom label,text=geomDA,left] at (0.4,1) {$A^{(D,1)}$};
        \node[geomA,below ] at (a1) {$A = \conv_{\partial D} A$};
        \node[geom label,text=geomInk,left] at (2.2,1.4) {$A^{(D,2)}$};
    \end{scope}
\end{tikzpicture}
        \caption{Left: the cone $D$. Right: the $D$-convex hull of $A = \{(0,0),(1,2),(2,1)\}$ from \cref{ex:2laminations_necessary} that requires two lamination steps.}
        \label{fig:2laminations_necessary}
    \end{figure}
\end{example}

\begin{example}
We continue \cref{ex:D_convex_hull_6points}, with the cone $D$ and the finite set $A$ in \cref{fig:adapted_cone}. We first compute the $\partial D$-convex hull of $A$, where $\partial D =\{x=0\} \cup \{y =0\} \cup \{x + y =0\}$. The resulting hull is pictured in \cref{fig:6points_partial} as the disjoint union of the violet polygon and the top-right point. Allowing lamination along additional directions in $D$ then fills in the remaining regions, shown in green. By \cref{thm:main_adapted_cone_lamination}, this procedure recovers the same hull from the $A$-adapted $D$-convex cone construction in \cref{fig:adapted_cone}, right.
    \begin{figure}[ht]
        \centering
        \begin{tikzpicture}[geometry]
    \coordinate (a1) at (0,0);
    \coordinate (a2) at (4.5,1.5);
    \coordinate (a3) at (3,-0.5);
    \coordinate (a4) at (1.5,-2.5);
    \coordinate (a5) at (3,-3.5);
    \coordinate (a6) at (-1.5,-2);

    \path[hull]
        (a1) -- (a2) -- (a5) -- (2,-2.5)
        -- (a4) -- (1,-2) -- (a6) -- cycle;

    \draw[geomInk,line width=0.8pt]
        (a1) -- (a2) -- (a5) -- (2,-2.5)
        -- (a4) -- (1,-2) -- (a6) -- cycle;
    \draw[geomInk,line width=0.8pt] (a6) -- (0,-2);

    \path[fill=Plum!30,draw=geomDA,line width=0.5pt]
        (a1) -- (0.5,-0.5) -- (a3) -- (a5)
        -- (2,-2.5) -- (a4) -- (1,-2) -- (0,-2) -- cycle;

    \draw[geomDA,line width=0.5pt] (a6) -- (0,-2);

    \foreach \i in {1,...,6}
        \node[A point] at (a\i) {};
\end{tikzpicture}
        \caption{The $\partial D$-convex hull of $A$ in violet; the $D$-convex hull of $A$ in green.}
        \label{fig:6points_partial}
    \end{figure}
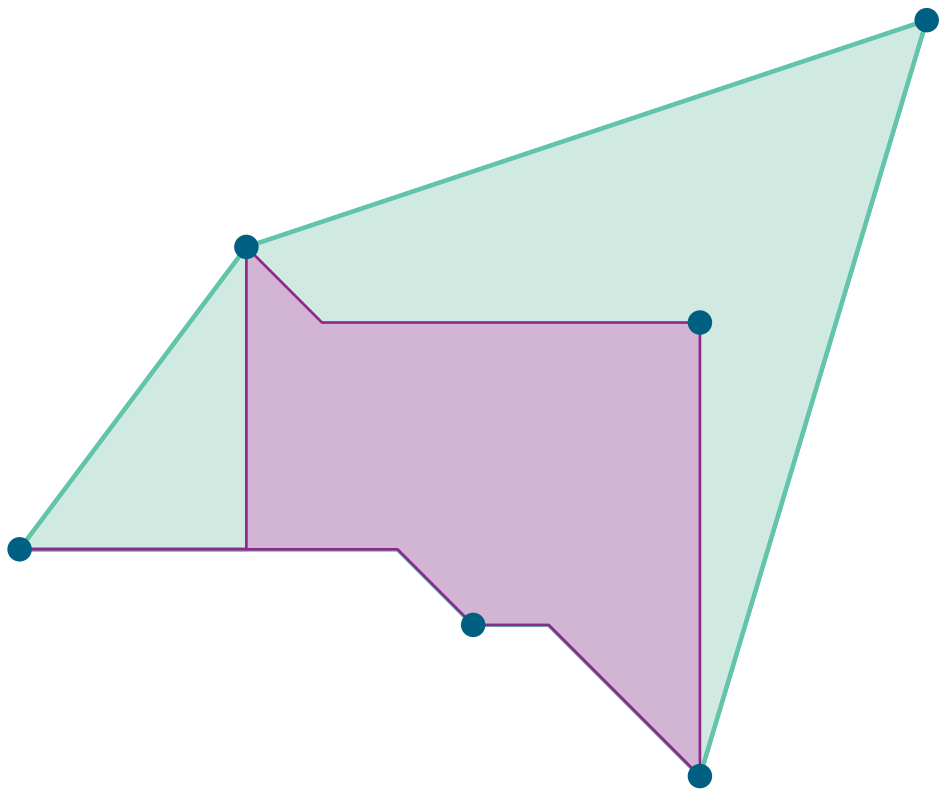
\end{example}

The forbidden patterns in \cref{thm:AM_separable_patterns} involve at most four points. In view of \cref{cor:patterns_connected}, it is therefore natural to consider the union
\[
\conv_D^{\scriptscriptstyle \leq 4} A = \bigcup_{\substack{B\subset A \\ |B|\leq 4}} \conv_D B
\]
of the $D$-convex hull of all four-point subsets of $A$. 
\begin{proposition}\label{prop:4-hulls_connected}
    Let $A\subset \R^2$ be a finite set of points in general position. If $\conv_D A$ is connected, then $\conv_D^{\scriptscriptstyle \leq 4} A$ is connected as well.
\end{proposition}
\begin{proof}
By \cref{thm:main_adapted_cone_lamination}$(i)$, we may assume without loss of generality that $D=\bigcup_{i=1}^m L_i$, with $m\geq2$, and choose linear functions $\ell_i$ with $\ell_i^{-1}(0)=L_i$.
Suppose, towards a contradiction, that $\conv_D^{\scriptscriptstyle\leq4}A$ is disconnected. Denote its connected components by $C_1,\dots,C_N$, with $N\geq2$. Choose representatives $a_j\in A\cap C_j$.
As discussed after the proof, for every $i\in[m]$ the intervals $\ell_i(C_1),\dots,\ell_i(C_N)$ are pairwise disjoint. Consequently, the ordering of the representatives induced by $\ell_i$ also orders the entire components.

These orderings form a separable sequence of permutations. Otherwise, \cref{thm:AM_separable_patterns} would give a forbidden pattern $\sigma_3$ or $\sigma_4$ and, by \cref{lemma:T3_pattern,lemma:T4_pattern}, the corresponding three or four representatives would form a $T_3$ or $T_4$ configuration. Their $D$-convex hull would be connected (cf. \cref{cor:patterns_connected}) and contained in $\conv_D^{\scriptscriptstyle\leq4}A$, contradicting the fact that the representatives belong to distinct connected components.

A first splitting of this separable sequence partitions the components, and therefore $A$, into two nonempty groups. Denote them by $A_1$ and $A_2$. For every $i\in[m]$, either
\[
\max_{A_1}\ell_i<\min_{A_2}\ell_i
\qquad\text{or}\qquad
\max_{A_2}\ell_i<\min_{A_1}\ell_i.
\]
Thus all differences $a-b$, with $a\in A_1$ and $b\in A_2$, lie in the same elementary sector $\Sigma$ of $\R^2\setminus D$.

Without loss of generality, 
$\Sigma$ is the positive quadrant $\{x>0, y>0\}$.
Then, there exists $p\in\R^2$ such that
\[
A_1\subset p+\Sigma,
\qquad
A_2\subset p-\Sigma.
\]
Since $\Sigma$ and $-\Sigma$ contain no direction of $D$, we have $x(v)y(v)\leq0$ for every $v\in D$. Hence
\[
f(\cdot)=-x(\cdot-p)\,y(\cdot-p)
\]
is $D$-convex. Moreover, $f$ is strictly negative on $A$, so the definition of the $D$-convex hull gives
\[
\conv_D A\subset(p+\Sigma)\cup(p-\Sigma).
\]
Both disjoint open sectors on the right meet $A$, and therefore meet $\conv_D A$. This contradicts the assumed connectedness of $\conv_D A$.
\end{proof}

We briefly explain the disjointness of the intervals used in the proof. Suppose that two distinct connected components of $\conv_D^{\scriptscriptstyle\leq4}A$ have overlapping images under some $\ell_i$. Since the endpoints of these intervals are attained at points of $A$, there exist a point $a\in A$ in one component and a point $b$ in the other such that $\ell_i(a)=\ell_i(b)$. By \cref{lemma:union_connected_comp}, we can choose $B\subset A$, with $|B|\leq4$, such that $\conv_D B$ is connected and contains $b$. The $D$-segment $[a,b]$ then implies that $\conv_D(B\cup\{a\})$ is connected. Thus it suffices to establish the proposition for sets of five points: connectedness of $\conv_D(B\cup\{a\})$ would imply connectedness of $\conv_D^{\scriptscriptstyle\leq4}(B\cup\{a\})$, placing $a$ and $b$ in the same connected component of $\conv_D^{\scriptscriptstyle\leq4}A$, a contradiction. This five-point case can be verified by a technical but elementary case analysis, which we omit for the sake of readability.

\begin{remark}\label{rmk:Caratheodory8}
    Note that \cref{prop:4-hulls_connected} combined with \cref{lemma:one_step_lamination} imply that the Carath\'eodory number is finite and at most $8$. Indeed, assuming connectedness and otherwise working in each connected component, 
    \[
    \conv_D A = (\conv_D^{\scriptscriptstyle \leq 4} A)^{(D,1)}.
    \]
    Therefore, each point is either already in the hull of at most four points of $A$, or it is obtained via one lamination step between two hulls of at most four points each. This gives an upper bound of eight points. 
    Sets of points that are not in general position can be perturbed and examined under a limiting procedure. This can make the Carath\'eodory number only decrease.
    We will see later in \cref{sec:Caratheodory} that the $8$ can actually be improved to $5$, using different techniques.
\end{remark}

\section{Planar Carath\'{e}odory number}\label{sec:Caratheodory}

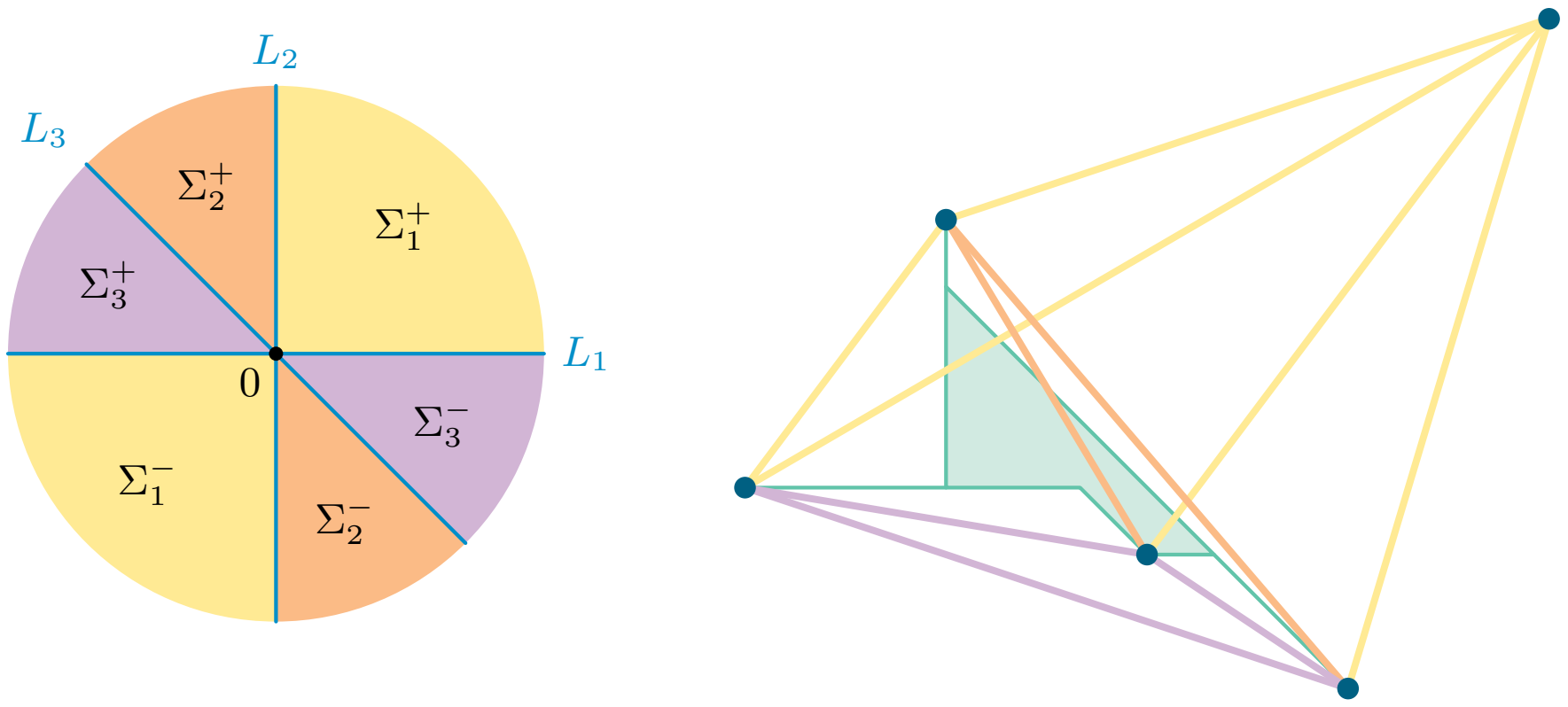
\begin{figure}[ht]
    \centering
    \begin{tikzpicture}[geometry]
    \begin{scope}
        \foreach \rotation/\sign in {0/+,180/-} {
            \begin{scope}[rotate=\rotation]
                \foreach \i/\start/\finish/\colour in {
                    1/0/90/Goldenrod!60,
                    2/90/135/Apricot!95,
                    3/135/180/Plum!30
                } {
                    \path[fill=\colour]
                        (0,0) -- (\start:2)
                        arc[start angle=\start,end angle=\finish,radius=2]
                        -- cycle;

                    \pgfmathsetmacro{\midangle}{(\start+\finish)/2}
                    \node[geom label] at (\midangle:1.35)
                        {$\Sigma_{\i}^{\sign}$};
                }
            \end{scope}
        }

        \draw[geomD,line width=0.8pt] (-2,0) -- (2,0)
            node[geomD,right] {$L_1$};
        \draw[geomD,line width=0.8pt] (0,-2) -- (0,2)
            node[geomD,above] {$L_2$};
        \draw[geomD,line width=0.8pt] (315:2) -- (135:2)
            node[geomD,above left] {$L_3$};

        \fill[black] (0,0) circle (1.5pt);
        \node[geom label,below left] at (0,0) {$0$};
    \end{scope}

    \begin{scope}[xshift=5cm,yshift=1cm]
        \coordinate (a1) at (0,0);
        \coordinate (a2) at (4.5,1.5);
        \coordinate (a4) at (1.5,-2.5);
        \coordinate (a5) at (3,-3.5);
        \coordinate (a6) at (-1.5,-2);

        \path[hull]
            (0,-0.5) -- (0,-2) -- (1,-2)
            -- (a4) -- (2,-2.5) -- cycle;

        \draw[geomInk,line width=0.8pt]
            (a1) -- (0,-0.5);
        \draw[geomInk,line width=0.8pt]
            (a6) -- (0,-2);
        \draw[geomInk,line width=0.8pt]
            (a5) -- (2,-2.5);

        \foreach \i/\j in {1/2,1/6,2/4,2/5,2/6}
            \draw[Goldenrod!60,line width=1.5pt] (a\i) -- (a\j);

        \foreach \i/\j in {1/4,1/5}
            \draw[Apricot!95,line width=1.5pt] (a\i) -- (a\j);

        \foreach \i/\j in {4/5,4/6,5/6}
            \draw[Plum!30,line width=1.5pt] (a\i) -- (a\j);

        \foreach \i in {1,2,4,5,6}
            \node[A point] at (a\i) {};
    \end{scope}
\end{tikzpicture}
    \caption{Left: The elementary sectors determined by $D = L_1 \cup L_2 \cup L_3$ with each pair of opposite sectors $\Sigma_i^{\pm}$ assigned the same color. Right: The induced edge coloring of the graph on a finite set $A \subset \R^2$. An edge is assigned color $i$ when its direction belongs to  $\Sigma_i^{\pm}$. $\conv_D A$ is shaded in green.}
\label{fig:cone_colored_graph}
\end{figure}

This last section is devoted to the Carath\'eodory number of planar directional convexity. Our goal is to prove that there is a bound for the Carath\'eodory numbers in \cref{thm:main_caratheodory} for finite sets and then extend the result to compact sets. By \cref{thm:main_adapted_cone_lamination}$(i)$, to establish the upper bound of five it suffices to consider one-dimensional cones
\begin{equation}\label{eq:one-dim_cone}
D = \bigcup_{i=1}^m L_i
\end{equation}
where the lines $L_i$ are enumerated counterclockwise. We use the open elementary sectors $\Sigma_i^\pm$ defined in the preliminaries and assign a color $i$ to each opposite pair $\Sigma_i^+,\Sigma_i^-$, as in \cref{fig:cone_colored_graph}. 

Consider a finite set $A\subset \R^2$. The following allows us to work with points in general position. 
\begin{proposition}\label{prop:general_position}
    If \cref{thm:main_caratheodory} holds for finite $A\subset\R^2$ in general position with respect to $D$, then \cref{thm:main_caratheodory} holds for any finite $A\subset\R^2$.
\end{proposition}
\begin{proof}
Assume that $D$ spans $\R^2$, and fix two distinct lines in $D$. Let $A\subset\R^2$ be finite and let $p\in\conv_D A$.

For each $\varepsilon>0$ and each $a\in A$, choose a four-point $T_4$ configuration $T_{a,\varepsilon}$, using the two fixed directions, contained in the ball of radius $\varepsilon$ around $a$, and whose central parallelogram contains $a$ in its interior. In particular, $a\in\conv_D T_{a,\varepsilon}$. We can choose these configurations so that
\[
A_\varepsilon=\bigcup_{a\in A}T_{a,\varepsilon}
\]
is in general position with respect to $D$, possibly by sufficiently small perturbations of the four points. Analogously, we can assume that $A_\varepsilon\cup\{p\}$ is in general position. By construction, $A\subset\conv_D A_\varepsilon$, and hence
\[
p\in\conv_D A\subset\conv_D A_\varepsilon.
\]
Applying the assumed result to $A_\varepsilon$, choose $B_\varepsilon\subset A_\varepsilon$ with $|B_\varepsilon|\leq5$ and $p\in\conv_D B_\varepsilon$. Along a sequence $\varepsilon\to0$, we may assume that $|B_\varepsilon|=r\leq5$ is constant and write $B_\varepsilon=\{b_{\varepsilon,1},\dots,b_{\varepsilon,r}\}$, with $b_{\varepsilon,j}\to b_j\in A$ for every $j$. Set $B=\{b_1,\dots,b_r\}\subset A$, so that $|B|\leq5$.
Every $D$-convex function $f:\R^2\to\R$ is continuous. Therefore, along the chosen sequence,
\[
f(p)\leq\max_{1\leq j\leq r}f(b_{\varepsilon,j})
\longrightarrow
\max_{1\leq j\leq r}f(b_j)=\max_{b\in B}f(b).
\]
Since this holds for every $D$-convex function $f$, we obtain $p\in\conv_D B$.
\end{proof}

Therefore, from now on we assume that $A$ is in general position with respect to $D$. For each $i\in [m]$, construct a graph $\Gamma_i(A)$ whose vertices are the points in $A$, and edges are
\[
[a,b] \in E(\Gamma_i(A)) \qquad \text{if and only if} \qquad b-a \notin \Sigma_i^+ \cup \Sigma_i^-.
\]
In other words, consider the complete graph $K_A$ with vertex set $A$ and color each edge $[a,b]\in E(K_A)$ according to the sector $\Sigma_i^\pm$ where $b-a$ belongs to, as in \cref{fig:cone_colored_graph}, right. Then $\Gamma_i(A)$ is obtained from $K_A$ by removing the edges of color $i$.

We will use connectedness properties of the graphs $\Gamma_i$ to construct our witness set of at most five points for any $p\in \conv_D A$. We begin by relating the graphs to the possible partitions of $A$.
\begin{proposition}\label{prop:conv_connected_graphs_connected}
    Let $D\subset \R^2$ be as in \eqref{eq:one-dim_cone}, and $A\subset\R^2$ finite in general position with respect to $D$. Then, $\conv_D A$ is connected if and only if $\Gamma_i(A)$ is connected for all $i\in[m]$.
\end{proposition}
\begin{proof}
Suppose first that $\conv_D A$ is disconnected. Its connected components have pairwise disjoint images under every $\ell_j$, since otherwise a $D$-segment would join two distinct components. The separable-permutation argument used in the proof of \cref{prop:4-hulls_connected}, applied to these components, gives a nontrivial partition $A=A_1\sqcup A_2$ and an elementary sector $\Sigma_i^+$ such that $b-a\in\Sigma_i^+$ for every $a\in A_1$ and $b\in A_2$. Thus $\Gamma_i(A)$ has no edge between $A_1$ and $A_2$, and is disconnected.

Conversely, suppose that $\Gamma_i(A)$ is disconnected. Without loss of generality, $\Sigma_i^+$ is the positive quadrant $\{x>0,y>0\}$. Then $\Gamma_i(A)$ is the incomparability graph of the coordinatewise order. Its connected components are totally ordered: indeed, along an edge, the comparison with a vertex in another component cannot change. Consequently, there is a nontrivial partition $A=A_1\sqcup A_2$ satisfying
\[
\max_{A_1}x<\min_{A_2}x,
\qquad
\max_{A_1}y<\min_{A_2}y.
\]
Thus there exists $p\in\R^2$ such that
\[
A_1\subset p+\Sigma_i^-,
\qquad
A_2\subset p+\Sigma_i^+.
\]
Since $\Sigma_i^+$ and $\Sigma_i^-$ contain no direction of $D$, we have $x(v)y(v)\leq0$ for every $v\in D$. Hence
\[
f(\cdot)=-x(\cdot-p)\,y(\cdot-p)
\]
is $D$-convex. Moreover, $f$ is strictly negative on $A$, so the definition of the $D$-convex hull gives
\[
\conv_D A\subset(p+\Sigma_i^-)\cup(p+\Sigma_i^+).
\]
Both disjoint open sectors on the right meet $A$, and therefore meet $\conv_D A$. Thus $\conv_D A$ is disconnected.
\end{proof}

\begin{example}
Consider the point configuration $A$ in \cref{fig:cone_colored_graph}, right. Removing all edges of color $1$, namely yellow, from the complete graph isolates the top-right point. Thus, $\Gamma_1(A)$ is disconnected and it follows from \cref{prop:conv_connected_graphs_connected} that $\conv_D A$ is also disconnected: it is the union of the green polygonal shape and the top-right point.
\end{example}

For the remainder of the section, it will be important to consider specific cyclic unions of elementary sectors. This is reminiscent of the cutter used in \cref{sec:filled_cone_to_boundary}.
\begin{definition}
For $i=1,\dots,m$ let
\[
S_i^+ := \overline{\Sigma_{i+1}^+\cup\dots\cup\Sigma_m^+\cup\Sigma_1^-\cup\dots\cup\Sigma_{i-1}^-}, \qquad S_i^- := -S_i^+ ,
\]
be the closure of the union of the $m-1$ consecutive elementary sectors following $L_{i+1}^\pm$ counterclockwise (with the convention $L_{m+1}^+=L_1^-$); it is the closed convex cone bounded by the half-lines $L_{i+1}^\pm$ and $L_i^\mp$, and its angle is smaller than $\pi$. We call $S_1^\pm,\dots,S_m^\pm$ the \emph{extended sectors} of $D$, and $p+S_i^\pm$ the extended sectors \emph{at} a point $p\in\R^2$. Note that $S_i^+\cup S_i^-\cup\Sigma_i^+\cup\Sigma_i^-=\R^2$ for all $i\in[m]$, and that these four cones have pairwise disjoint interiors.
\end{definition}
The boundary of $S_i^+$ consists of the half-lines $L_{i+1}^+$ and $L_i^-$, and $S_i^+$ contains
precisely the $m$ consecutive half-lines $L_{i+1}^+,\dots,L_m^+,L_1^-,\dots,L_i^-$; similarly for
$S_i^-$. Therefore, every extended sector contains exactly one of $L_j^+$, $L_j^-$ for each
$j\in[m]$. For $m=2$ the extended sectors
are the closures of the elementary ones, i.e., the four closed quadrants when $D$ is the union of
the coordinate axes; the initial cutter $T_0$ in the first case of proof of \cref{thm:main_adapted_cone_lamination}, $(i)$ (see the orange cone in \cref{fig:cutters}, left), is an extended sector for $\partial D$.

We also require a notion for the fact that $A$ covers enough space around a certain point.
\begin{definition}
Let $A\subset\mathbb{R}^2$ be finite, $D\subset \R^2$ be as in \eqref{eq:one-dim_cone}, and $p\in\mathbb{R}^2$. We say that $A$ \emph{surrounds} $p$ (or that $p$ \emph{is surrounded by} $A$) if every extended sector at $p$ contains a point of $A$, that is, 
\[
A\cap(p+S_i^+)\neq\emptyset \quad \text{and} \quad A\cap(p+S_i^-)\neq\emptyset, \qquad \text{for all } i=1,\dots,m.
\]
\end{definition}

\begin{example} 
    Consider the configuration $A$ in \cref{fig:surrounding}. By definition, we have 
    \begin{align*}
         A \cap (p+S_1^+) &= A\cap (p+\overline{\Sigma_2^+ \cup \Sigma_3^+}) = \{a_1\}, & A \cap (p+S_1^-) &= A\cap (p+\overline{\Sigma_2^- \cup \Sigma_3^-}) = \{a_4\}, \\
         A \cap (p+S_2^+) &= A\cap (p+\overline{\Sigma_3^+ \cup \Sigma_1^-}) = \{a_1,a_3,a_5\}, & A \cap (p+S_2^-) &= A\cap (p+\overline{\Sigma_3^- \cup \Sigma_1^+}) = \{a_2\},\\
         A \cap (p+S_3^+) &= A\cap (p+\overline{\Sigma_1^- \cup \Sigma_2^-}) = \{a_3,a_4, a_5\}, & A \cap (p+S_3^-) &= A\cap (p+\overline{\Sigma_1^+ \cup \Sigma_2^+}) = \{a_2\}.
    \end{align*}
    Since all six intersections are nonempty, $A$ surrounds $p$.
    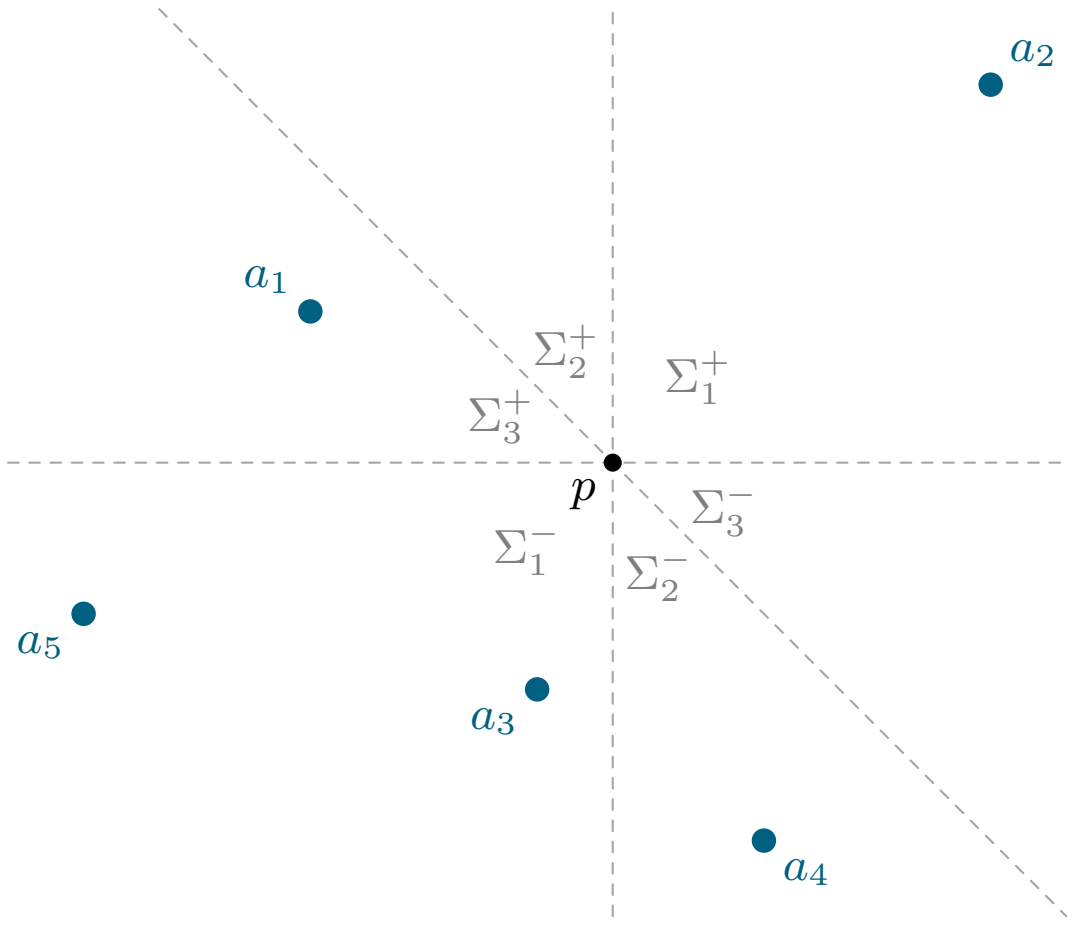
\begin{figure}[ht]
        \centering
        \begin{tikzpicture}[geometry]
    \coordinate (a1) at (0,0);
    \coordinate (a2) at (4.5,1.5);
    \coordinate (a3) at (1.5,-2.5);
    \coordinate (a4) at (3,-3.5);
    \coordinate (a5) at (-1.5,-2);
    \coordinate (p) at (2,-1);

    \begin{scope}[shift={(p)}]
        \draw[arrangement] (-4,0) -- (3,0);
        \draw[arrangement] (0,-3) -- (0,3);
        \draw[arrangement] (-3,3) -- (3,-3);

        \foreach \angle/\label in {
            45/{\Sigma_1^+},
            112.5/{\Sigma_2^+},
            157.5/{\Sigma_3^+},
            225/{\Sigma_1^-},
            292.5/{\Sigma_2^-},
            337.5/{\Sigma_3^-}
        }
            \node[geom label, gray] at (\angle:0.8) {$\label$};
    \end{scope}

    \foreach \i in {1,...,5}
        \node[A point] at (a\i) {};

    \node[geomA,above left]  at (a1) {$a_1$};
    \node[geomA,above right] at (a2) {$a_2$};
    \node[geomA,below left]  at (a3) {$a_3$};
    \node[geomA,below right] at (a4) {$a_4$};
    \node[geomA,below left]  at (a5) {$a_5$};

    \fill[black] (p) circle (1.7pt);
    \node[geom label,below left] at (p) {$p$};
\end{tikzpicture}
        \caption{The five-point configuration $A$ surrounding $p$ with respect to the cone $D$ consisting of the three dashed lines.}
    \label{fig:surrounding}
    \end{figure}
\end{example}

The proof of the Carath\'eodory theorem relies on the fact that, under mild conditions that will be specified, $p\in \conv_D A$ if and only if $A$ surrounds $p$. Then it will be enough to prove that for such $A$ there is a witness set $B\subset A$ of size at most five that still surrounds $p$. Without loss of generality, up to translation, we can and will assume that $p=0$, the origin. 

\begin{proposition}\label{prop:in_conv_when_surrounded}
    Let $A\cup \{0\}\subset \R^2$ and let $\conv_D A$ be connected. Then, $0\in \conv_D A$ if and only if $0$ is surrounded by $A$.
\end{proposition}
\begin{proof}
If $A$ does not surround $0$, some extended sector, say $S_i^+$, is disjoint from $A$. Without loss of generality, $S_i^+$ is the closed positive quadrant. Since $D\subset S_i^+\cup S_i^-$, the function
\[
f(x,y)=(x+\varepsilon)_+(y+\varepsilon)_+
\]
is $D$-convex. For sufficiently small $\varepsilon>0$, it vanishes on $A$ but is positive at $0$, proving that $0\notin\conv_D A$.

Conversely, suppose that $0\notin\conv_D A$. The radial-projection argument in the proof of \cref{lemma:one_step_lamination}, applied to the compact connected set $\conv_D A$, gives an extended sector disjoint from $\conv_D A$. 
Indeed, since $\conv_D A$ is compact and connected, its radial projection onto the unit circle is a compact connected arc. This arc cannot contain both directions of any line $L_j$. The complementary arc therefore contains at least $m$ of the $2m$ ray directions of $D$, and hence contains $m$ consecutive ones. The corresponding rays span an extended sector $S_i^\pm$ disjoint from $\conv_D A$, and therefore from $A$.
Hence, $A$ does not surround $0$.
\end{proof}

Putting together \cref{prop:conv_connected_graphs_connected,prop:in_conv_when_surrounded}, we obtain the following characterization for a point in the $D$-convex hull.
\begin{corollary}\label{cor:surround_and_connect}
    Let $A\cup \{0\}\subset \R^2$ be in general position with respect to $D$, and let $B\subset A$. Then, $0\in \conv_D B$ if and only if there exists $B'\subset B$ such that
    \begin{enumerate}
        \item $B'$ surrounds $0$;
        \item $\Gamma_i(B')$ is connected for every $i\in [m]$.
    \end{enumerate}
\end{corollary}
\begin{proof}
    Suppose that $0\in\conv_D B$. Let $C$ be the connected component of $\conv_D B$ containing $0$, and set $B'=B\cap C$. By \cref{lemma:union_connected_comp}, we have $\conv_D B'=C$. Thus \cref{prop:conv_connected_graphs_connected,prop:in_conv_when_surrounded} imply that $B'$ surrounds $0$ and that every $\Gamma_i(B')$ is connected.

    Conversely, if $B'\subset B$ satisfies $(i)$ and $(ii)$, the same two propositions give $0\in\conv_D B'\subset\conv_D B$.
\end{proof}
Notice that \cref{prop:conv_connected_graphs_connected,cor:surround_and_connect} also hold without the general position assumption. Indeed, the representatives of distinct connected components are automatically in general position, and the incomparability graph argument still applies when considering the strict coordinatewise order.

In order for a point to belong to the $D$-convex hull of a finite set, this set needs to satisfy both properties listed in \cref{cor:surround_and_connect}. We therefore record in the following definition those points of $A$ that fail to satisfy each single property.
\begin{definition}
    Fix $p\in \R^2$. A point $a\in A$ is called 
    \begin{enumerate}
        \item \emph{essential} if $A\setminus\{a\}$ does not surround $p$; otherwise $a$ is called \emph{removable};
        \item \emph{cut vertex for $\Gamma_i(A)$} if $\Gamma_i(A\setminus\{a\})$ has more connected components than $\Gamma_i(A)$.
    \end{enumerate} 
    We denote by $\ess(A)$ the set of essential points; by $\cut(\Gamma_i(A))$ the set of cut vertices for $i$, and by $\cut(A) = \cup_{i\in [m]} \cut(\Gamma_i(A))$ the set of all cut vertices.
\end{definition}
Then, \cref{cor:surround_and_connect} states that $0\in \conv_D B$ if and only if, up to replacing $B$ with a subset, its points are all essential and they are not cut vertices. We are left to prove that a set of such points has cardinality at most five. The following are technical lemmas devoted to bound the number of points with these special properties. We start with the essential points.

\begin{lemma}\label{lemma:essential}
    Let $A\subset\R^2$ be finite, with $A\cap D=\emptyset$, and assume that $A$ surrounds $0$. Then there exists $B\subset A$ with $|B|\leq 4$ that surrounds $0$. Moreover, if $|A|\geq5$, then $|\ess(A)|\leq3$. In the equality case, exactly four elementary sectors are occupied by $A$: three contain one essential point each, and the fourth contains all nonessential points. This fourth sector is opposite to the sector containing one of the essential points.
\end{lemma}
\begin{proof}
For two consecutive occupied elementary sectors, call the number of unoccupied elementary sectors between them their \emph{gap}. The gaps sum to the total number of unoccupied elementary sectors. Since each extended sector contains $m-1$ consecutive elementary sectors, $A$ surrounds $0$ precisely when every gap is at most $m-2$. A point is essential if and only if it is alone in its elementary sector and the sum of its two adjacent gaps is at least $m-2$.

Suppose that at least five sectors are occupied. If there were three essential points, two of them would lie in sectors that are not consecutive in the cyclic order of occupied sectors. Their four adjacent gaps would be distinct and would sum to at least $2m-4$. This is impossible, since there are at most $2m-5$ unoccupied sectors altogether. Hence there are at most two essential points.
Choose an inclusion-minimal subset $B\subset A$ surrounding $0$. Every point of $B$ is essential and occupies a different sector, so the preceding observation gives $|B|\leq4$.

Now suppose that $|A|\geq5$. If at least five sectors are occupied, we already have $|\ess(A)|\leq2$. Otherwise, at most four sectors are occupied, and at least one contains multiple points, none of which is essential. Hence $|\ess(A)|\leq3$. Equality forces exactly four occupied sectors: three containing one essential point each, and the fourth containing all remaining points.

Finally, order the four occupied elementary sectors cyclically, with the fourth containing all nonessential points. The two gaps adjacent to the first occupied sector and the two adjacent to the third occupied sector account for all $2m-4$ unoccupied sectors, without overlap. Between the second and fourth occupied sectors, through the third, there are therefore $m-2$ unoccupied sectors and one occupied sector. This gives exactly $m-1$ elementary sectors, thus the second and fourth sectors are opposite, proving the final assertion.
\end{proof}

For an example of a configuration with three essential points, see \cref{fig:cut=3_4}, left.
The following lemma gives a version of the Carath\'eodory theorem, but just for one color.
\begin{lemma}\label{lemma:one_color_Caratheodory}
    Let $A\cap D = \emptyset$. Assume that $A$ surrounds $0$ and that $\Gamma_i(A)$ is connected for a given $i\in[m]$. Then, there exists $B\subset A$, $|B|\leq 5$, such that $B$ surrounds $0$ and $\Gamma_i(B)$ is connected.
\end{lemma}
\begin{proof}
By \cref{lemma:essential}, choose $B\subset A$ with $|B|\leq4$ surrounding $0$, with at most one point in each elementary sector. Since $B$ meets both $S_i^+$ and $S_i^-$, and every point of one is adjacent to every point of the other in $\Gamma_i(B)$, the points of $B$ in their union induce a connected graph.

\noindent\emph{\underline{Case 1}: $B$ meets neither $\Sigma_i^+$ nor $\Sigma_i^-$}.
Then $\Gamma_i(B)$ is already connected because all points in $S_i^+$ are connected to all points in $S_i^-$.

\noindent\emph{\underline{Case 2}: $B$ meets exactly one of $\Sigma_i^+$ and $\Sigma_i^-$}.
Assume that it meets $\Sigma_i^+$. Then there must be an edge $[a,b]$ of $\Gamma_i(A)$ with $a\in A\cap\Sigma_i^+$ and $b\in A\cap(S_i^+\cup S_i^-)$.
Replace the unique point of $B\cap\Sigma_i^+$ by $a$ and add $b$. Surrounding is preserved because the replacement lies in the same elementary sector. The point $b$ joins the connected part in $S_i^+\cup S_i^-$ through a point in the opposite extended sector, and $a$ is adjacent to $b$. Thus the resulting graph is connected and the set has at most five points.

\noindent\emph{\underline{Case 3}: $B$ meets both $\Sigma_i^+$ and $\Sigma_i^-$}.
By the same connectivity argument, choose one point in each of these elementary sectors, together with a neighbor in $A\cap(S_i^+\cup S_i^-)$ for each. If the neighbors lie in the same $S_i^\pm$, add any point of $A$ in the opposite extended sector. These at most five points induce a connected graph and surround $0$: they meet all four regions $\Sigma_i^\pm,S_i^\pm$, and every extended sector other than $S_i^\pm$ contains one of $\Sigma_i^+,\Sigma_i^-$.
\end{proof}

For the cut vertices, we need to prove a graph-theoretic statement about the cardinality of such a set. The following generalizes several results of \cite{AAM82:BiconnectedGraphs} from the two-color case (namely a graph and its complement) to the multi-color case.

\begin{lemma}\label{lemma:cut_graph}
Let $K_A$ be the complete graph on a set $A$ with $|A|\geq 4$, with the coloring of the edges $E(K_A)\to [m]$. For each $i\in[m]$ let $\Gamma_i$ be the graph obtained from $K_A$ by deleting the edges of color $i$. Assume every $\Gamma_i$ is connected. Then
\begin{enumerate}
    \item $\cut(\Gamma_i)\cap \cut (\Gamma_j) = \emptyset$ for all $i\neq j \in [m]$;
    \item if there exist $i\neq j \in[m]$ such that $\cut(\Gamma_i), \cut (\Gamma_j) \neq \emptyset$, then $\left|\displaystyle \bigcup_{i\in[m]} \cut(\Gamma_i) \right|\leq 4$.
\end{enumerate}
\end{lemma}
\begin{proof}
    $1.$ Assume that $a\in \cut(\Gamma_1)$, namely the graph $\Gamma_1\setminus\{a\}$ is disconnected. Denote these by $C_1, \ldots, C_r$. Then, all the edges between each pair $C_k, C_l$ have color $1$. Therefore, for every $i\neq 1$, $\Gamma_i\setminus\{a\}$ contains the complete multipartite graph between $C_1, \ldots, C_r$. Hence, it is connected and $a\notin \cut(\Gamma_i)$ for $i\neq 1$. 

    $2.$ We begin by proving that two cut vertices of color $1$ and $2$ respectively must form a leaf edge in at least one of $\Gamma_1, \Gamma_2$. Let $a\in \cut(\Gamma_1)$, $b\in \cut(\Gamma_2)$. Assume $b$ is not a leaf in $\Gamma_1$. Then $\Gamma_1 \setminus\{a,b\}$ has at least two components. These are connected through edges of color $1$, hence $\Gamma_2 \setminus \{a,b\}$ is connected. Therefore, since $b\in\cut(\Gamma_2)$, one of the components of $\Gamma_2 \setminus \{b\}$ is forced to be $\{a\}$. Namely $a$ is a leaf of $\Gamma_2$.

    Moreover, each vertex can be a leaf of at most one color. Indeed, if $a$ is a leaf for $\Gamma_1$, then all but one edges at $a$ have color $1$, so they all belong to $\Gamma_i$ for $i\neq 1$. Since $|A|\geq 4$, this proves the claim. 

    Let $m_i=|\cut(\Gamma_i)|$. By assumption, without loss of generality, $m_1,m_2>0$. We first prove that $m_i\leq 2$ for all $i$. Indeed, assume by contradiction that $a_1,a_2,a_3 \in \cut(\Gamma_1)$, and let $b\in \cut(\Gamma_2)$. Then, each pair $(a_j,b)$ gives a leaf edge of either $\Gamma_1$ or $\Gamma_2$. This is impossible for three or more pairs. 
    Finally, since each vertex can be a leaf of only one color, and each pair of cut vertices for distinct colors must produce a leaf, we get that
    \[
    \sum_{i< j} m_i m_j \leq \sum_{i} m_i, \qquad 0\leq m_i\leq 2.
    \]
    This leaves us with only a few admissible nonzero cardinalities: $(1,1)$, $(2,1)$, $(2,2)$ or $(1,1,1)$ and in each of the cases 
    \[\left|\displaystyle \bigcup_{i\in[m]} \cut(\Gamma_i) \right|\leq 4. \qedhere
    \]
\end{proof}

We summarize and develop further the possible cases for the cut vertices of the point set $A$.
\begin{corollary}\label{cor:cut_vertices_patterns}
    Let $A\cup\{0\}$ be in general position with respect to $D$, $|A|\geq 4$, and $\Gamma_i(A)$ is connected for all $i\in[m]$. Then, up to relabeling the indices, exactly one of the following holds:
    \begin{enumerate}
        \item $\cut(A) = \cut(\Gamma_1(A))$;
        \item $\cut(A) = \cut(\Gamma_1(A)) \sqcup \cut(\Gamma_2(A)) = \{a\} \sqcup \{b\}$;
        \item $\cut(A) = \cut(\Gamma_1(A)) \sqcup \cut(\Gamma_2(A)) = \{a,b\} \sqcup \{c\}$;
        \item $\cut(A) = \cut(\Gamma_1(A)) \sqcup \cut(\Gamma_2(A)) = \{a,b\} \sqcup \{c,d\}$, and $\conv_D A = \conv_D \cut(A)$;
        \item $\cut(A) = \cut(\Gamma_1(A)) \sqcup \cut(\Gamma_2(A)) \sqcup \cut(\Gamma_3(A)) = \{a\} \sqcup \{b\} \sqcup \{c\}$.
    \end{enumerate}
    Moreover, the following leaf relation holds:
    \begin{equation}\label{eq:leaf_relation}
        a \in \cut(\Gamma_1(A)), b \in \cut(\Gamma_2(A)) \Rightarrow 
        \begin{cases}
            b \text{ is a leaf of } \Gamma_1(A) \text{ with edge } [a,b], \text{ or} \\
            a \text{ is a leaf of } \Gamma_2(A) \text{ with edge } [a,b].
        \end{cases}
    \end{equation}
\end{corollary}
\begin{proof}
    The case distinction follows from the proof of \cref{lemma:cut_graph}, as well as \cref{eq:leaf_relation}. The only thing left to prove is the $D$-hull property in the case $|\cut(A)|=4$. 
    Each of the four pairs $(a,c),(a,d),(b,c),(b,d)$ produces, by \cref{eq:leaf_relation}, a leaf edge of $\Gamma_1(A)$ or $\Gamma_2(A)$. A given point can be the leaf for at most one pair: it is a leaf of at most one of the graphs (proof of \cref{lemma:cut_graph}) and a leaf has only one neighbor. So the four pairs produce four different leaves, i.e., each of $a,b,c,d$ is the leaf for exactly one pair, and the pair is formed with a point of the other class. Up to renaming inside the classes, this means: $c$ is a leaf of $\Gamma_1(A)$ with edge $[a,c]$, $b$ is a leaf of $\Gamma_2(A)$ with edge $[b,c]$, $d$ is a leaf of $\Gamma_1(A)$ with edge $[b,d]$, and $a$ is a leaf of $\Gamma_2(A)$ with edge $[a,d]$. In particular, every $e\in A\setminus\cut(A)$ satisfies
    \[
        [e,c],\,[e,d]\ \text{have color }1,\qquad [e,a],\,[e,b]\ \text{have color }2 .
    \]
    Such a configuration is displayed in \cref{fig:cut=3_4}, right.
    Without loss of generality, $\Sigma_1^+ = \{x>0,y>0\}$, and $x(\cdot),y(\cdot)$ are its associated linear functions. We call two points comparable if both coordinates of their difference have the same sign, i.e., one of the points is below and to the left of the other. Then $[u,v]$ has color $1$ exactly when $u$ and $v$ are comparable. So $\Gamma_1(A)$ is the incomparability graph of this order on $A$, and by general position no two points of $A$ share a coordinate.

    Along the path $c-a-b-d$ consecutive points are incomparable and the other pairs are comparable. We may assume that $c$ is below-left of $d$. Then $b$ is above-right of $c$, otherwise $b$ would be below-left of $d$, with which it is incomparable; likewise $a$ is below-left of $d$. Since $a$ is incomparable with $c$ and $b$ is incomparable with $d$, the point $a$ is northwest or southeast of $c$, and $b$ is northwest or southeast of $d$. These two choices cannot coincide: in both cases $a$ would be below-left of $b$, contradicting the incomparability of $a$ and $b$. Exchanging the two coordinates if necessary, $a$ is southeast of $c$ and $b$ is northwest of $d$. Collecting the inequalities, and using once more that $a$ and $b$ are incomparable, we obtain
    \[
        x(c)<x(b)<x(a)<x(d),\qquad y(a)<y(c)<y(d)<y(b).
    \]
    Thus, by \cref{lemma:T4_pattern}, the points $a,b,c,d$ form a $T_4$ configuration with respect to the two lines bounding $\Sigma_1^+$.
    Let now $e\in A\setminus\cut(A)$. By the colors above, $e$ is comparable with $c$ and with $d$, and incomparable with $a$ and with $b$. Hence $x(c)<x(e)<x(d)$ and $y(c)<y(e)<y(d)$. As $y(e)>y(c)>y(a)$, the incomparability with $a$ gives $x(e)<x(a)$; as $y(e)<y(d)<y(b)$, the incomparability with $b$ gives $x(e)>x(b)$. So $e$ lies in the rectangular interior of the $T_4$ configuration. This shows $A\subset\conv_D\cut(A)$, and therefore $\conv_D A=\conv_D\cut(A)$.
    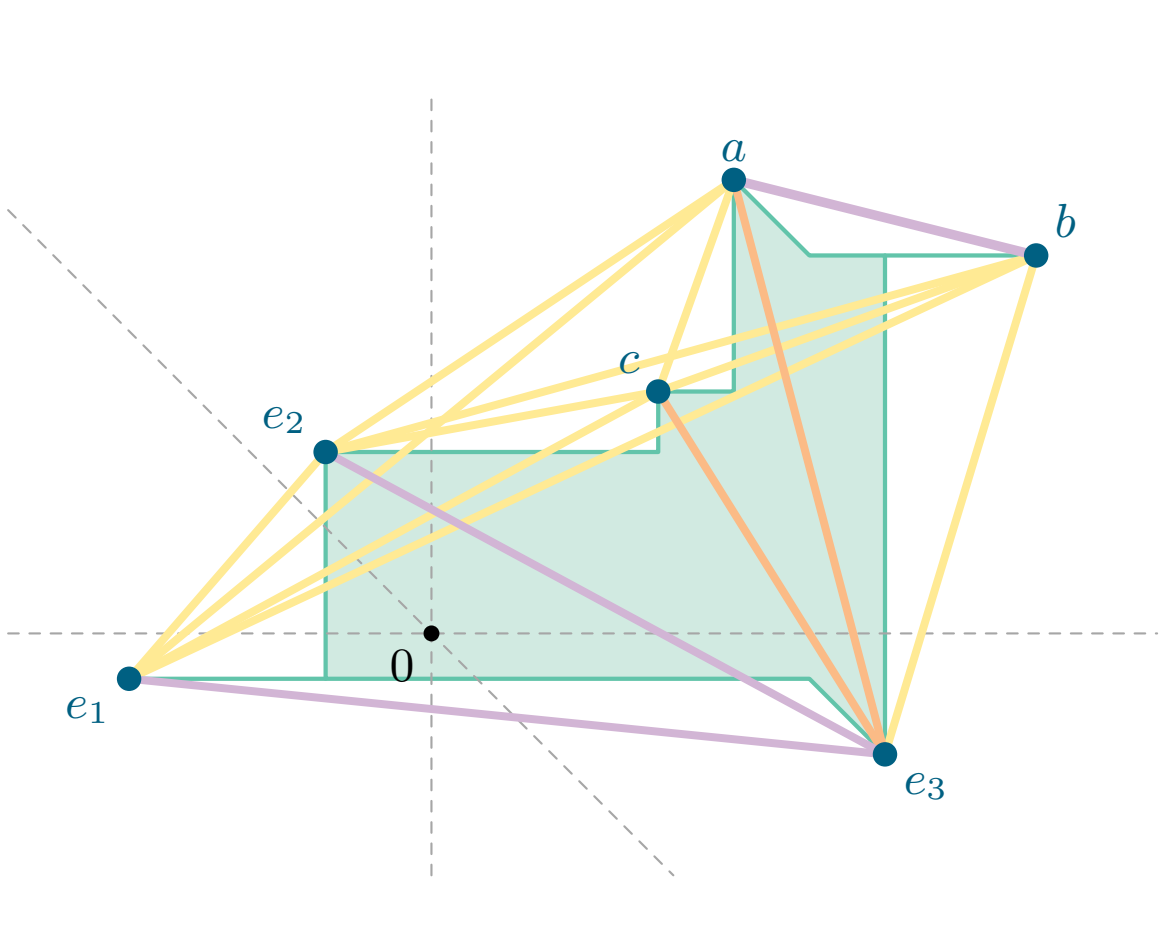
\begin{figure}[ht]
        \centering
        \begin{tikzpicture}[geometry]
    \begin{scope}
        \coordinate (e1) at (-2,-0.3);
        \coordinate (e2) at (-0.7,1.2);
        \coordinate (e3) at (3,-0.8);

        \coordinate (a) at (2,3);
        \coordinate (b) at (4,2.5);
        \coordinate (c) at (1.5,1.6);

        \path[hull]
            (-0.7,-0.3) -- (e2)
            -- (1.5,1.2) -- (c)
            -- (2,1.6) -- (a)
            -- (2.5,2.5) -- (3,2.5)
            -- (e3) -- (2.5,-0.3) -- cycle;

        \draw[geomInk,line width=0.8pt]
            (e1) -- (-0.7,-0.3);
        \draw[geomInk,line width=0.8pt]
            (3,2.5) -- (b);

        \draw[arrangement] (-2.8,0) -- (4.8,0);
        \draw[arrangement] (0,-1.6) -- (0,3.6);
        \draw[arrangement] (-2.8,2.8) -- (1.6,-1.6);

        \foreach \u/\v in {
            a/c,a/e1,a/e2,
            b/c,b/e1,b/e2,b/e3,
            c/e1,c/e2,e1/e2%
        }
            \draw[Goldenrod!60,line width=1.5pt] (\u) -- (\v);

        \foreach \u/\v in {a/e3,c/e3}
            \draw[Apricot!95,line width=1.5pt] (\u) -- (\v);

        \foreach \u/\v in {e1/e3,e2/e3}
            \draw[Plum!30,line width=1.5pt] (\u) -- (\v);
        \draw[Plum!30,line width=1.8pt] (a) -- (b);

        \foreach \name in {a,b,c,e1,e2,e3}
            \node[A point] at (\name) {};

        \node[text=geomA,above]       at (a) {$a$};
        \node[text=geomA,above right] at (b) {$b$};
        \node[text=geomA,above left]  at (c) {$c$};
        \node[text=geomA,below left]  at (e1) {$e_1$};
        \node[text=geomA,above left]  at (e2) {$e_2$};
        \node[text=geomA,below right] at (e3) {$e_3$};

        \fill[black] (0,0) circle (1.5pt);
        \node[geom label,below left] at (0,0) {$0$};
    \end{scope}

    \begin{scope}[xshift=7.7cm,yshift=1cm]
        \coordinate (a) at (0.8,-2.6);
        \coordinate (b) at (-0.65,2.8);
        \coordinate (c) at (-1,-0.7);
        \coordinate (d) at (0.95,1.1);

        \coordinate (e1) at (-0.38,0.3);
        \coordinate (e2) at (0.4,0.1);

        \path[hull] (-0.65,-0.7) rectangle (0.8,1.1);
        \draw[geomInk,line width=1pt]
            (a) -- (0.8,-0.7)
            (b) -- (-0.65,1.1)
            (c) -- (-0.65,-0.7)
            (d) -- (0.8,1.1);

        \draw[arrangement] (-2.1,0) -- (2.2,0);
        \draw[arrangement] (0,-2.8) -- (0,2.8);
        \draw[arrangement] (-1.9,1.9) -- (1.9,-1.9);

        \foreach \u/\v in {
            a/d,b/c,c/d,
            c/e1,c/e2,d/e1,d/e2%
        }
            \draw[Goldenrod!60,line width=1.2pt] (\u) -- (\v);

        \foreach \u/\v in {
            a/b,a/c,b/d,
            a/e1,a/e2,b/e1,b/e2%
        }
            \draw[Apricot!95,line width=1.2pt] (\u) -- (\v);

        \draw[Plum!30,line width=1.2pt] (e1) -- (e2);

        \foreach \name in {a,b,c,d,e1,e2}
            \node[A point] at (\name) {};

        \node[text=geomA,below] at (a) {$a$};
        \node[text=geomA,above] at (b) {$b$};
        \node[text=geomA,left]  at (c) {$c$};
        \node[text=geomA,right] at (d) {$d$};

        \node[text=geomA,above left]  at (e1) {$e_1$};
        \node[text=geomA,below right] at (e2) {$e_2$};

        \fill[black] (0,0) circle (1.3pt);
        \node[geom label,below left] at (0,0) {$0$};
    \end{scope}
\end{tikzpicture}
        \caption{Case distinction in \cref{cor:cut_vertices_patterns}. Left: $|\cut(A)|=3$. Right: $|\cut(A)|=4$.}
        \label{fig:cut=3_4}
    \end{figure}
\end{proof}

\begin{proposition}\label{prop:deletion_point}
    Let $A\cup\{0\}$ be in general position with respect to $D$. Assume that $|A|\geq 6$, $\conv_D A$ is connected, and $0\in \conv_D A$. Then, there exists $a\in A$ such that $a\notin \ess(A) \cup \cut(A)$.
\end{proposition}
\begin{proof}
    By \cref{lemma:essential}, $|\ess(A)|\leq 3$; by \cref{lemma:cut_graph}, there are two cases for the cut vertices: they are either all of one color, or distributed among several colors according to the patterns in \cref{cor:cut_vertices_patterns}.

    Assume that there is an index, say $i=1$, such that $\cut(A) = \cut(\Gamma_1(A))$. Then, \cref{lemma:one_color_Caratheodory} gives $B\subsetneq A$ with $|B|\leq 5$ that surrounds $0$ with $\Gamma_1(B)$ connected. So the points in $A\setminus B$ are not essential. Our goal is to find one such point that is also not a cut vertex. For all points $a\in A\setminus B$ denote by $d_B(a)$ the distance of $a$ from $B$ in $\Gamma_1 A$, namely the number of edges in the shortest path from $a$ to any vertex of $B$ inside $\Gamma_1 A$. This is a positive but finite integer for any $a\in A\setminus B$, because $\Gamma_1 A$ is connected. Let $a_1 \in A\setminus B$ be the maximizer of $d_B(a_1)$. Then, $a_1\notin \cut(\Gamma_1(A))$. Indeed, since all other $a \in A\setminus B$ have a path to $B$ that does not go through $a_1$, removing that point does not disconnect any other path, so the graph stays connected. Hence, $a_1$ is the required point in the claim.

    Assume now that there are cut-vertices of two colors, without loss of generality color $1$ and color $2$. As long as $|\cut(A)|\leq 2$, the claim follows. Therefore, since $|\cut(A)|\leq 4$ we are left with two cases. 
    
    \noindent\emph{\underline{Case 1}: $|\cut(A)|=3$}. Then the only nontrivial situation is when also $|\ess(A)|=3$ and $A=\ess(A)\sqcup\cut(A)$. By \cref{lemma:essential}, without loss of generality one of the essential points, $e_1$, lies in $\Sigma_1^-$ and all the cut vertices lie in $\Sigma_1^+$. Assume $\cut(A)=\{a,b,c\}$ with $a\in\cut(\Gamma_i(A))$, $b\in\cut(\Gamma_j(A))$, $c\in\cut(\Gamma_k(A))$, with $j,k\neq i$. By \eqref{eq:leaf_relation}, up to relabeling, $b$ is a leaf of $\Gamma_i(A)$ with neighbor $a$, and $a$ is a leaf of $\Gamma_k(A)$ with neighbor $c$. In particular,
    \[
    [e,b] \text{ has color } i \; \forall e\in A\setminus \{a,b\}, \qquad [e,a] \text{ has color } k \; \forall e\in A\setminus \{a,c\}.
    \]
    In particular, the edges $[e_1,b]$ and $[e_1,a]$ have colors $i$ and $k$, respectively. However, since $e_1 \in \Sigma_1^-$ and $a,b \in \Sigma_1^+$, the color of both such edges is $1$. This gives a contradiction, since $i\neq k$.
    
    \noindent\emph{\underline{Case 2}: $|\cut(A)|=4$}. Then by \cref{cor:cut_vertices_patterns} we have that $\conv_D A = \conv_D \cut(A)$. Pick any $e\in A\setminus\cut(A)$. Since $\conv_D(A\setminus\{e\})=\conv_D A$ is connected and contains $0$, by \cref{cor:surround_and_connect}, $A\setminus\{e\}$ surrounds $0$, that is, $e\notin\ess(A)$. Since
    $e\notin\cut(A)$ by choice, $e$ is the required point. 
\end{proof}

This allows us to finally prove that the Carath\'eodory number of directional convexity is $5$ when the complement of the cone has enough connected components.
\begin{proposition}\label{prop:caratheodory_five}
Let $D\subset\R^2$ be a closed origin-symmetric semialgebraic cone such that $\R^2\setminus D$ has at least four connected components. Then $c(D) = 5$.
\end{proposition}
\begin{proof}
    We prove that $c(D)\leq 5$. By \cref{thm:main_adapted_cone_lamination} we may assume that $D$ is as in \eqref{eq:one-dim_cone}, and by \cref{prop:general_position} that $A\cup\{p\}$ is in general position with respect to $D$; after a translation, $p=0$. We may moreover assume that $\conv_D A$ is connected. If not, by \cref{lemma:union_connected_comp}, we may replace $A$ by its intersection with one of the connected components of $\conv_D A$.
    If $|A|\leq5$ there is nothing to prove. If $|A|\geq6$, \cref{prop:deletion_point} gives a point $a\in A$ with $a\notin\ess(A)\cup\cut(A)$. Since $a$ is not essential, $A\setminus\{a\}$ surrounds $0$; since $a$ is not a cut vertex, $\Gamma_i(A\setminus\{a\})$ is connected for every $i\in[m]$. By \cref{prop:conv_connected_graphs_connected} the hull $\conv_D(A\setminus\{a\})$ is connected, and then by \cref{prop:in_conv_when_surrounded} it contains $0$. Hence $A\setminus\{a\}$ satisfies the same hypotheses as $A$, and the induction hypothesis provides $B\subset A\setminus\{a\}\subsetneq A$ with $|B|\leq5$ and $0\in\conv_D B$.

    We now prove that $c(D)\geq 5$ by constructing for every cone $D$ a set $A$ of five points with $0\in\conv_D A$ and $0\notin \conv_D B$ for any $B\subsetneq A$. Let $\Sigma_1, \Sigma_k \subset \R^2\setminus D$, for some $k\in\{2,\dots,m\}$, and assume without loss of generality that $\Sigma_1^+$ is the positive quadrant, with bounding linear coordinates $x(\cdot),y(\cdot)$. Then $S_1^+, S_1^-$ are the second and fourth quadrants, $\Sigma_k^+\subset S_1^+$, $\Sigma_k^-\subset S_1^-$, and $\Sigma_1^-$ is the third quadrant. 
    Up to rescaling one of the coordinates, we may moreover assume that $(-3,5)\in\Sigma_k^+$. For a sufficiently large $t>0$, consider the set $A=\{a_1,\dots,a_5\}$ given by
    \[
    a_1=(1,1),\quad a_2=(-t,\tfrac53t),\quad a_3=(\tfrac32,-\tfrac52),\quad a_4=(-1,-4),\quad a_5=(-2t,-3).
    \]
    For every $B\subset A$ we have $D_B\subset D_A\subset D$, hence $\conv_{D_A}B=\conv_D B$ by \cref{thm:main_adapted_cone_lamination}$(i)$. We may therefore replace $D$ by $D_A$. Since $\Sigma_1^\pm$ and $\Sigma_k^\pm$ are disjoint from $D$, they are still elementary sectors of $D_A$, and we keep the same notation for them.
    By construction, the following hold (see \cref{fig:lower_bound}):
    \begin{enumerate}
        \item $a_1\in\Sigma_1^+$, $a_2\in\Sigma_k^+$, $a_3\in\Sigma_k^-$, $a_4,a_5\in\Sigma_1^-$;
        \item $[a_1,a_2]$, $[a_2,a_3]$, $[a_2,a_4]$ have color $k$, and $[a_2,a_5]$ has color $1$;
        \item $[a_1,a_4]$, $[a_3,a_4]$, $[a_1,a_5]$, $[a_3,a_5]$ have color $1$, while $[a_4,a_5]\in E(\Gamma_1(A))$.
    \end{enumerate}
    \begin{figure}[ht]
        \centering
        \begin{tikzpicture}[geometry,scale=0.5]
    \coordinate (a1) at (1,1);
    \coordinate (a2) at (-4,{20/3});
    \coordinate (a3) at (1.5,-2.5);
    \coordinate (a4) at (-1,-4);
    \coordinate (a5) at (-8,-3);

    \path[hull]
        (-4,6) -- (a1) -- (1,-2) -- (a3)
        -- (-1,-2.5) -- (a4) -- (-2,-3) -- (-4,-3) -- cycle;
    \draw[geomInk,line width=0.8pt]
        (a2) -- (-4,6)
        (a5) -- (-4,-3);

    \draw[arrangement] (-8.6,0) -- (2.4,0);
    \draw[arrangement] (0,-4.6) -- (0,7.25);
    \draw[arrangement] (-7.25,7.25) -- (2.4,-2.4);

    \foreach \i/\j in {2/5,4/1,4/3,5/1,5/3}
        \draw[Goldenrod!60,line width=1.2pt] (a\i) -- (a\j);

    \foreach \i/\j in {2/1,2/3,2/4,1/3}
        \draw[Apricot!95,line width=1.2pt] (a\i) -- (a\j);

    \draw[Plum!30,line width=1.2pt] (a4) -- (a5);

    \foreach \i in {1,...,5}
        \node[A point] at (a\i) {};

    \node[geom label,text=geomA,above right=0.8pt] at (a1) {$a_1$};
    \node[geom label,text=geomA,above=1pt]       at (a2) {$a_2$};
    \node[geom label,text=geomA,below right=0.8pt] at (a3) {$a_3$};
    \node[geom label,text=geomA,below=1pt]       at (a4) {$a_4$};
    \node[geom label,text=geomA,below left=0.8pt]  at (a5) {$a_5$};

    \fill[black] (0,0) circle (1.5pt);
    \node[geom label,text=black,above right] at (0,0) {$0$};
\end{tikzpicture}
        \caption{Lower-bound configuration in the proof of \cref{prop:caratheodory_five}, for $t=4$.}
        \label{fig:lower_bound}
    \end{figure}
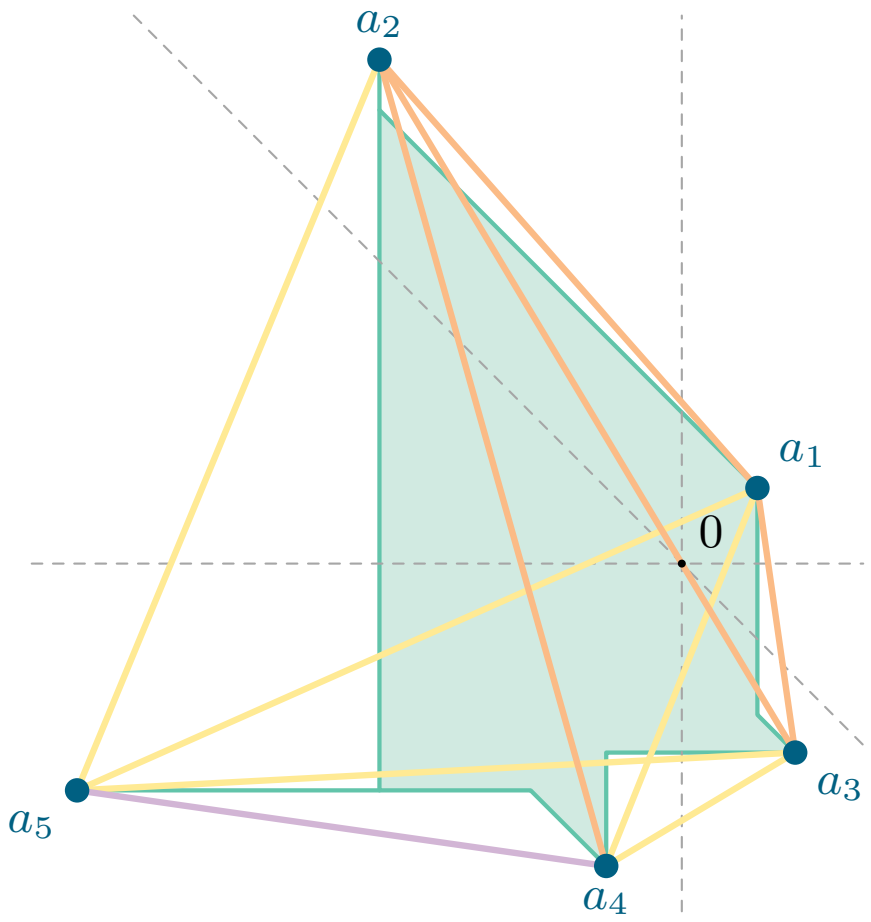
    Since the four occupied elementary sectors form two pairs of opposite sectors, $A$ surrounds $0$. Moreover, $A\cap S_1^+=\{a_2\}$, $A\cap S_1^-=\{a_3\}$ and $A\cap S_k^-=\{a_1\}$, hence $\ess(A)=\{a_1,a_2,a_3\}$. By $(2)$ and $(3)$, the graph $\Gamma_1(A)$ is connected, and the edges of color $1$ form a connected spanning subgraph of every $\Gamma_i(A)$ with $i\neq 1$. Hence $0\in\conv_D A$ by \cref{cor:surround_and_connect}.

    Let now $B\subsetneq A$ and suppose that $0\in\conv_D B$. By \cref{cor:surround_and_connect}, there exists $B'\subset B$ that surrounds $0$ and such that $\Gamma_i(B')$ is connected for every $i\in[m]$. Then $\{a_1,a_2,a_3\}\subset B'\subsetneq A$. If $a_5\notin B'$, then $a_2$ is isolated in $\Gamma_k(B')$. Otherwise, $a_4\notin B'$ and $a_5$ is isolated in $\Gamma_1(B')$. In either case we obtain a contradiction, concluding the proof.
\end{proof}

\begin{example}\label{ex:caratheodory6}
    Consider the cone $D=\{(x,y)\in\R^2:xy(x+y)=0\}$ and the six point set 
    \[
    A = \{(0,0), (4.5, 1.5), (5,-0.5), (1.5,-2.5), (3,-3.5), (-1.5,-2)\}.
    \]
    For each $i \in [6]$, we remove one point of $A$ and compute the $D$-convex hull of the remaining 5 points. As illustrated in \cref{fig:Caratheodory_6points}, the union of these six $D$-convex hulls covers the full $D$-convex hull of $A$:
    \[
    \conv_D A = \bigcup_{i=1}^6 \conv_D(A \setminus \{a_i\}).
    \]
    It follows that for every $p \in \conv_D A$ there exists a 5-point subset $B$ of $A$ such that $p \in \conv_D B$.
    \begin{figure}[ht]
        \centering
        \begin{tikzpicture}[geometry]
    \coordinate (a1) at (0,0);
    \coordinate (a2) at (4.5,1.5);
    \coordinate (a3) at (5,-0.5);
    \coordinate (a4) at (1.5,-2.5);
    \coordinate (a5) at (3,-3.5);
    \coordinate (a6) at (-1.5,-2);

    \tikzset{
        hull hatch/.style 2 args={
            draw=#1, line width=0.8pt, fill=none,
            path picture={
                \begin{scope}[shift={(path picture bounding box.center)},rotate=#2]
                    \draw[draw=#1,line width=0.3pt,line cap=butt]
                        \foreach \h in {-96,-93,...,96} {
                            (-96pt,\h pt) -- (96pt,\h pt)
                        };
                \end{scope}
            }
        },
        omit 2/.style={hull hatch={Cerulean}{0}},
        omit 3/.style={hull hatch={BurntOrange}{90}},
        omit 4/.style={
            fill=Goldenrod!50,
            fill opacity=0.9,
            draw=Goldenrod,
            line width=0.8pt
        },
        omit 5/.style={hull hatch={Plum}{45}},
        omit 6/.style={hull hatch={ForestGreen!70!black}{135}}
    }

    \path[omit 4]
        (a1) -- (4.5,0) -- (a3) -- (3,-0.5)
        -- (a5) -- (1.5,-2) -- (0,-2) -- cycle;
    \draw[Goldenrod,line width=0.8pt]
        (a2) -- (4.5,0);
    \draw[Goldenrod,line width=0.8pt]
        (a6) -- (0,-2);

    \path[omit 2]
        (a1) -- (0.5,-0.5) -- (3,-0.5)
        -- (a5) -- (2,-2.5) -- (a4)
        -- (1,-2) -- (0,-2) -- cycle;
    \draw[Cerulean,line width=0.8pt]
        (3,-0.5) -- (a3);
    \draw[Cerulean,line width=0.8pt]
        (a6) -- (0,-2);

    \path[omit 3]
        (0,-0.5) -- (0,-2) -- (1,-2)
        -- (a4) -- (2,-2.5) -- cycle;
    \draw[BurntOrange,line width=0.8pt]
        (a1) -- (0,-0.5);
    \draw[BurntOrange,line width=0.8pt]
        (a6) -- (0,-2);
    \draw[BurntOrange,line width=0.8pt]
        (a5) -- (2,-2.5);
    \draw[BurntOrange,line width=0.9pt] (a2) circle (5pt);

    \path[omit 5]
        (a1) -- (4.5,0) -- (a3) -- (1.5,-0.5)
        -- (a4) -- (1,-2) -- (0,-2) -- cycle;
    \draw[Plum,line width=0.8pt]
        (a2) -- (4.5,0);
    \draw[Plum,line width=0.8pt]
        (a6) -- (0,-2);

    \path[omit 6]
        (a1) -- (4.5,0) -- (a3) -- (3,-0.5)
        -- (a5) -- (2,-2.5) -- (a4)
        -- (1.5,-1.5) -- cycle;
    \draw[ForestGreen!70!black,line width=0.8pt]
        (a2) -- (4.5,0);

    \foreach \i in {2,...,6}
        \node[
            circle,
            draw=RubineRed,
            line width=0.9pt,
            inner sep=0pt,
            minimum size=7pt
        ] at (a\i) {};

    \foreach \i in {1,...,6}
        \node[A point] at (a\i) {};

    \node[geomA,above left]  at (a1) {$a_1$};
    \node[geomA,above right] at (a2) {$a_2$};
    \node[geomA,right]       at (a3) {$a_3$};
    \node[geomA,below left]  at (a4) {$a_4$};
    \node[geomA,below right] at (a5) {$a_5$};
    \node[geomA,below left]  at (a6) {$a_6$};

    \begin{scope}[xshift=2cm]
    \node[
        circle,
        draw=RubineRed,
        line width=0.9pt,
        inner sep=0pt,
        minimum size=8pt
    ] at (6,0.5) {};
    \node[anchor=west] at (6.5,0.5)
        {$\conv_D(A\setminus\{a_1\})$};

    \foreach \omit in {2,...,6} {
        \path[omit \omit]
            (5.7,{1.1-0.6*\omit-0.18})
            rectangle (6.3,{1.1-0.6*\omit+0.18});
        \node[anchor=west] at (6.5,{1.1-0.6*\omit})
            {$\conv_D(A\setminus\{a_{\omit}\})$};
    }
    \end{scope}
\end{tikzpicture}
        \caption{The six $D$-convex hulls $\conv_D(A\setminus\{a_i\})$, $i\in[6]$, are shown in different colors and patterns, from \cref{ex:caratheodory6}. Their union is $\conv_D A$.}
        \label{fig:Caratheodory_6points}
    \end{figure}
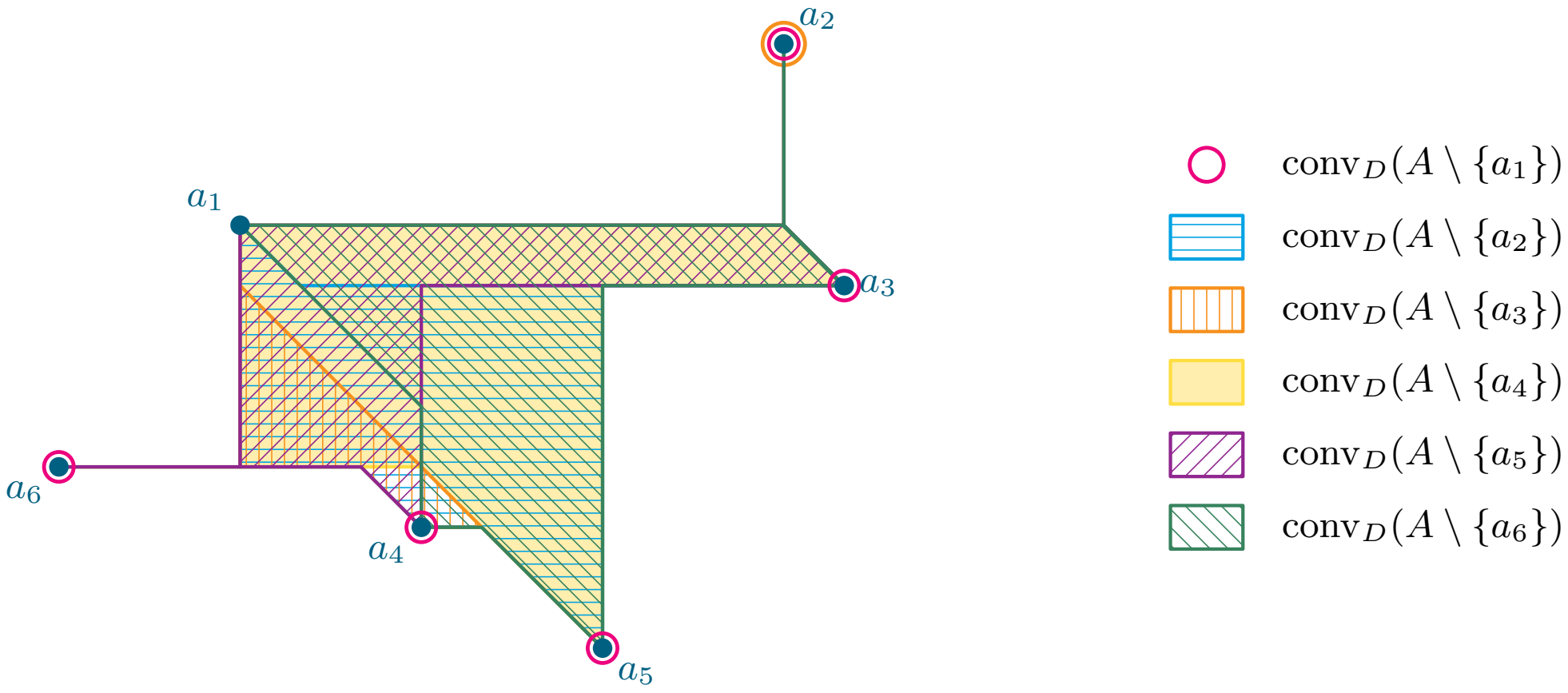
\end{example}

\begin{proposition}\label{prop:caratheodory_three}
Let $D\subset\R^2$ be a closed origin-symmetric semialgebraic cone such that $\R^2\setminus D$ has at most two connected components. Then $c(D) = 3$.
\end{proposition}
\begin{proof}
If $D=\R^2$, the statement is the classical Carath\'eodory theorem. Otherwise, after an invertible linear change of coordinates, we may assume that
\[
\Sigma_1^+=\{x>0,y>0\},
\qquad
\R^2\setminus D=\Sigma_1^+\cup\Sigma_1^-,
\qquad
D=\{xy\leq0\}.
\]
Fix $p\in\conv_D A$. Assume that $p=0$ and by \cref{lemma:union_connected_comp}, that $\conv_D A$ is connected.
Then, $\Gamma_1(A)$ is connected and therefore $A^{(D,1)}$ is connected as well. By \cref{thm:main_adapted_cone_lamination,lemma:one_step_lamination} applied to $A^{(D,1)}=A^{(D_A,1)}$, we have $0\in A^{(D,2)}$.
If $0\in A^{(D,1)}$, two points suffice. 
Otherwise, there exist $a_1,a_2,a_3,a_4\in A$ such that $u\in[a_1,a_2]$, $v\in[a_3,a_4]$, and $0\in[u,v]$, where all three segments are $D$-segments. If $u$ or $v$ is an endpoint of its segment, three points suffice; the same holds if the line through $0,u,v$ contains either segment.

Otherwise, without loss of generality, $u$ lies in the second quadrant $\Sigma_2^+ = \{x<0,y>0\}$, and $a_1$ as well. Rotate the segment $[u,v]$ around the origin, moving $u$ towards $a_1$. The opposite intersection varies continuously as long as it remains in the relative interior of $[a_3,a_4]$; it can leave that segment only through an endpoint.
Therefore, either $u$ reaches $a_1$, giving
\[
0\in\conv_D\{a_1,a_3,a_4\},
\]
or the opposite intersection first reaches $a_3$ or $a_4$, giving, respectively,
\[
0\in\conv_D\{a_1,a_2,a_3\}
\qquad\text{or}\qquad
0\in\conv_D\{a_1,a_2,a_4\}.
\]
In every case, three points suffice.

Finally, the $D$-convex hull of $\{(0,0),(1,0),(1,-1)\}$ is the entire triangle: it is swept out by $D$-segments joining $(0,0)$ to its vertical edge. An interior point belongs to no hull of two of its vertices. Thus the bound is sharp, and $c(D)=3$.
\end{proof}

Putting these two cases together, we give the full characterization of the Carath\'eodory number of planar $D$-convexity.

\begin{proof}[Proof of \cref{thm:main_caratheodory}]
    For a finite set $A\subset\R^2$, the case $c(D)=3$ is proved in \cref{prop:caratheodory_three}, and the case $c(D)=5$ in \cref{prop:caratheodory_five}.

    Let now $A\subset\R^2$ be compact and $p\in\conv_D A$. Fix two distinct lines in $D$. Similarly to \cref{prop:general_position}, for every $\varepsilon>0$ and every $a\in A$, choose a four-point $T_4$ configuration $T_{a,\varepsilon}$ using these directions, contained in the ball of radius $\varepsilon$ around $a$, such that
    \[
    a\in\operatorname{int}(\conv_D T_{a,\varepsilon}).
    \]
    These interiors form an open cover of $A$. By compactness, finitely many suffice; let $A_\varepsilon$ be the union of the corresponding four-point configurations. Then
    \[
    A\subset\conv_D A_\varepsilon,
    \qquad
    p\in\conv_D A_\varepsilon,
    \]
    and every point of $A_\varepsilon$ lies within distance $\varepsilon$ of $A$. By the result for finite sets, there exists $B_\varepsilon\subset A_\varepsilon$ with $|B_\varepsilon|\leq c(D)$ and $p\in\conv_D B_\varepsilon$.

    By compactness, along a sequence $\varepsilon\to0$ we may assume that $B_\varepsilon \ni b_{\varepsilon}\to b\in A$ for every $j$. Since $D$ spans $\R^2$, every $D$-convex function is continuous and therefore $p\in\conv_D B$, with $|B|\leq c(D)$.
\end{proof}

We conclude our work with a consequence of the finiteness of the Carath\'eodory number, namely that semialgebraicity of the hulls is inherited from semialgebraicity of the hulls of finite sets.
\begin{proof}[Proof of \cref{cor:main_semialg_hull_semialg}]
If $D$ does not span $\R^2$, the hull is either the set itself or the union of the $D$-segments with endpoints in it, so the conclusion follows from the classical Tarski--Seidenberg theorem.
Assume that $D$ spans $\R^2$, and let $A$ be compact and semialgebraic.
By the second part of \Cref{thm:main_adapted_cone_lamination}, 
\[\conv_D A =(\conv_{\partial D} A)^{(D,2)}.
\]
Since taking finitely many lamination steps with respect to a semialgebraic cone $D$ preserves semialgebraicity and compactness of the set, it is enough to show that $\conv_{\partial D} A$ is compact semialgebraic. This follows from the finiteness of Carath\'eadory number and Tarski--Seidenberg theorem. Indeed, by the algorithm of Matou\v{s}ek and Plech\'a\v{c} for computing directional hulls with respect to to finite cones \cite{MatPle98:SeparateCH}, the incidence set
\[
I_{\partial D}(A) = \big\{(p,a_1,\ldots,a_{c(\partial D)}) \mid a_1,\ldots,a_{c( \partial D)} \in A \text{ and } p\in\conv_{\partial D}\{a_1,\dots,a_{c(\partial D)}\}
\big\} \subset \R^2\times (\R^2)^{c(\partial D)}
\]
is compact semialgebraic. Moreover, by \cref{thm:main_caratheodory}, $\conv_{\partial D} A$ is  the projection of $I_{\partial D}(A)$ onto the first factor, so it is compact and semialgebraic by Tarski--Seidenberg theorem.
\end{proof}

\printbibliography

\vfill

\noindent \textsc{Chiara Meroni} \\
\textsc{ETH Institute for Theoretical Studies} \\ 
\url{chiara.meroni@eth-its.ethz.ch} \\

\noindent \textsc{Leonid Monin} \\
\textsc{EPFL Institute of Mathematics} \\ 
\url{leonid.monin@epfl.ch} \\

\noindent \textsc{Ladina Moor} \\
\textsc{Princeton University Department of Mathematics} \\ 
\url{lm1397@princeton.edu}

\end{document}